%% file: ANFM.tex
\documentclass[final,hidelinks,onefignum,onetabnum]{siamart251216}

\input{ex_shared}

\begin{document}

\maketitle

\begin{abstract}
  We study the inverse biharmonic wave scattering problems of determining the shape and location of an impenetrable obstacle from near-field data generated by the point sources. Using the propagation part of near-field data, we develop two near-field factorization methods to characterize the obstacle under either the Dirichlet or Neumann boundary condition, which rely on an outgoing-to-incoming operator or the transformation of near-field data to far-field data by the data-to-pattern operator. By estimating the asymptotic behavior between the near-field operator and the propagation near-field operator, we establish approximate factorization methods from only the near-field data. Numerical examples for the Dirichlet case are shown to confirm the effectiveness of our algorithms.
\end{abstract}



\section{Introduction}\label{sec:intro}

In this paper, we propose two approximate near-field factorization methods for solving the inverse biharmonic scattering problem, which has gained significant attention due to its wide application ranging from nondestructive testing, platonic grating stacks to acoustic black holes \cite{memmolo2018GuidedWavePropagation,movchan2009WaveScatteringPlatonic,pelat2020AcousticBlackHole}. Within the framework of Kirchhoff-Love thin-plate theory, the out-of-plane flexural displacement is governed by the biharmonic wave equation, together with the Sommerfeld radiation condition at infinity. The Dirichlet boundary condition models a clamped edge, where the deflection and its normal slope vanish, whereas the Neumann boundary condition models a free edge, where the bending moment and the effective shear force vanish.

To solve inverse scattering problems, one could adopt the optimization type methods, which reformulate the inverse problems as a minimization of a misfit functional between measured and simulated data. They can achieve high accuracy while they need solve the direct problem repeatedly. Chang \& Guo \cite{chang_optimization_2023} have introduced an optimization type method for the inversion of the obstacle. In addition to  optimization type method, sampling methods are a popular class of methods for solving inverse scattering problems, which can recover the shape and location of the obstacle with less prior information. Whereas far-field sampling methods are based on far-field patterns, near-field sampling  methods usually require multi-static measurement data in inverse biharmonic scattering.. To detect the obstacle using only near-field data, we adopt the near-field factorization methods, which can provide a necessary and sufficient condition characterizing the obstacle. 

The factorization method, originally introduced by Kirsch \cite{kirsch_factorization_2008}, has been extensively developed and applied to various inverse scattering problems including acoustic, elastic, electromagnetic and biharmonic wave scattering \cite{arens_linear_2001,ayala_factorization_2025,Hu_some_2013,kirsch_factorization_2008,kirsch_factorization_2004,zhuFactorizationMonotonicityMethods2026}, relying on the factorization of the far-field operator. A direct extension of this framework to near-field data is not feasible because the adjoint is defined via a bilinear form rather than the sesquilinear form in the factorization of the near-field operator. To remedy this, some techniques have been proposed, such as the construction of an outgoing-to-incoming (OtI) operator \cite{huNearfieldImagingScattering2014,yin_near_2016} or the connection between near-field and far-field data by a data-to-pattern operator \cite{harris_factorization_2026,ozochiawaeze2026FactorizationMethodClamped}. These approaches have been used to establish near-field factorization methods for the inverse problems involving acoustic, elastic, electromagnetic and biharmonic wave scattering.

This paper considers the inverse biharmonic wave scattering problem for impenetrable obstacle with either the Dirichlet or Neumann boundary condition from the near-field data generated by point sources. By introducing the OtI operator for the propagation component of the scattered field or connecting the far-field patterns with the propagation component of the scattered field directly, we would derive two easy-to-implement factorization methods based on the propagation near-field operator, which are valid for both the Dirichlet and Neumann obstacles. Motivated by the approximate factorization method for inverse acoustic scattering with phaseless total-field data, we propose two approximate factorization methods  using only the near-field data of the scattered field, in which we obtain the estimate of the difference between the near-field operator and the propagation near-field operator.

The organization of this paper is as follows. In Section 2, we formulate the direct and inverse biharmonic scattering problems and introduce the near-field operator and the propagation near-field operator. In Section 3, we introduce the OtI operator and the data-to-pattern operator, and we derive the characterization of the Dirichlet or Neumann  obstacle using the factorizations of the propagation near-field operator. In Section 4, we study the asymptotic behavior between the near-field operator and the propagation near-field operator. Section 5 reports numerical experiments to demonstrate the validity of the reconstruction algorithms.

\section{Direct and inverse scattering problems}
\label{sec:problem}

Let $D\subset\mathbb{R}^2$ be a bounded domain  with connected open complement $D^{\rm c}\coloneqq \mathbb{R}^2\setminus\overline{D}$, whose  boundary $\partial D$ is  $C^3$-smooth. Denote by $\bm{n}=(n_1,n_2)^{\top}$ the unit normal vector to the boundary $\partial D$ directing into the exterior of $D$. The direct scattering of the incident field $u^{\mathrm{in}}$ by the impenetrable obstacle $D$ is to seek the scattered field $u^{\rm sc} \in  H^2_{\mathrm{loc}}(D^{\rm c})$ satisfying
\begin{align}
	\label{eq:bvp-1}
	\Delta^2u^{\rm sc} - \kappa^4u^{\rm sc} &= 0 \quad \mathrm{ in}\; D^{\rm c},\\
	\label{eq:bvp-2}
	(\mathcal{B}_1 ( u^{\rm sc}+u^{\rm in}),\mathcal{B}_2 ( u^{\rm sc}+u^{\rm in})) &= {\bm 0} \quad \mathrm{on}\; \partial D,\\
	\label{eq:bvp-3}
	\lim\limits_{r\to\infty}\sqrt{r}\left(\frac{\partial u^{\rm sc}}{\partial r}
	-\mathrm{i}\kappa u^{\rm sc} \right)&=0\quad r=| \bm{ x } |,
\end{align}
where $\kappa>0$ is the wavenumber.
 \eqref{eq:bvp-2} corresponds to the Dirichlet boundary condition if $(\mathcal{B}_1v,\mathcal{B}_2v)=(v,\partial_{\bm{ n }}v)$, where $\partial_{\bm{n} }$   is the normal derivative, and \eqref{eq:bvp-2} corresponds to the Neumann boundary condition if $(\mathcal{B}_1v,\mathcal{B}_2v)=(Mv,Nv)$, where the boundary operators  $Mv$ and  $Nv$ (see \cite{chen_boundary_2010}) are defined as follows:
\begin{equation*}
	M v = \nu \Delta v + (1-\nu) M_0 v \quad
	\mathrm{ and } \quad
	N v = -\partial_{\bm{n} }\Delta v - (1-\nu) \partial_s N_0 v.
\end{equation*}
Here $\nu\in[0,1/2)$ denotes the Poisson ratio,
$\partial_s$ the tangential derivative;
 the boundary operators $M_0 v$ and $N_0 v$ are of the form
\begin{equation*}
	M_0 v = \sum_{i,j=1}^{2}n_in_j\frac{\partial^2v }{\partial x_i\partial x_j} 
	\quad
	\mathrm{ and } \quad
	N_0 v = -\Big\{  \big( \dfrac{\partial^2 v }{\partial x_1^2}-  \dfrac{\partial^2 v }{\partial x_2^2} \big)n_1n_2  - \dfrac{\partial^2v }{\partial x_1\partial x_2}(n_1^2 - n_2^2)
	\Big\}.
\end{equation*}
The Sommerfeld radiation condition \eqref{eq:bvp-3} holds uniformly with respect to all directions $\hat{\bm{ x }} = \bm{ x }/| \bm{ x } | \in  \mathbb{S}\coloneq\{\bm{ x }\in \mathbb{R}^2:| \bm{ x } | =1\} $, which leads to the following asymptotic behavior 
\begin{equation}
	\label{eq:asy}
	u^{\rm sc}(\bm{x}) = \dfrac{e^{\pi \mathrm{i}/4}}{\sqrt{8\pi\kappa}}
	\dfrac{e^{\mathrm{i}\kappa|\bm{x}|}}{|\bm{x}|^{1/2}}
	u^{\infty}(\hat{\bm{x}}) + O\left(\dfrac{1}{|\bm{x}|^{3/2}} \right) \quad |\bm{x}|\to\infty.
      \end{equation}
      where $u^{\infty}$ is the far-field pattern of the scattered field $u^{\mathrm{sc}}$.
      The fundamental solution $\mathbb{G}$  of the biharmonic wave equation admits the following form:
      \begin{equation}
	\label{eq:funda-bi}
	\mathbb{G}(\bm{x},\bm{y}) = \frac{1}{2\kappa^{2}}
	\left[\Phi_{\mathrm{i}\kappa}(\bm{x},\bm{y})- \Phi_{\kappa}(\bm{x},\bm{y}) \right],
\end{equation}
with $\Phi_{\kappa}(\bm{ x },\bm{ y })=\frac{\mathrm{ i }}{4} H^{(1)}_0(\kappa | \bm{ x }-\bm{ y } |)$
and $H^{(1)}_0$  the zero-order Hankel function of the first kind.

      The biharmonic scattering problem can be reformulated as follows:
      \begin{align}
	\label{eq:gbvp-1}
	\Delta^2w - \kappa^4w &= 0 \quad \mathrm{ in}\; D^{\rm c},\\
	\label{eq:gbvp-2}
	(\mathcal{B}_1 w,\mathcal{B}_2 w) &= 	(f_1 ,f_2 )\quad \mathrm{on}\; \partial D,\\
	\label{eq:gbvp-3}
	\lim\limits_{r\to\infty}\sqrt{r}\left(\frac{\partial w}{\partial r}
	-\mathrm{i}\kappa w\right)&=0\quad r=| \bm{ x } |,
      \end{align}
      As shown in \cite{bourgeois_well_2020}, the problem with the Dirichlet boundary condition exists a unique solution $w\in H^2_{\mathrm{ loc } }(D^c)$ for all $(f_1,f_2)\in H^{3/2}(\partial D )\times H^{1/2}(\partial D)$ and $\kappa>0$, whereas that with the Neumann boundary condition exists a unique solution $w\in H^2_{\mathrm{ loc } }(D^c)$ for all $(f_1,f_2)\in H^{3/2}(\partial D )\times H^{1/2}(\partial D)$ and $\kappa\not\in \mathcal{K}_{0}$, where $\mathcal{K}_{0}$ is a discrete set of positive number $\kappa_n$ ($n\in \mathbb{N}$) with $\kappa_n\to +\infty$. Throughout this paper, \emph{we assume $\kappa\not\in \mathcal{K}_0$ for the Neumann boundary condition case.}

      We make a prior assumption that there exists $R>0$ such that $\overline{D}\subset B_R$, where $B_R$ denotes the open ball centered at the origin with radius $R>0$. Denote by the scattered field $u^{\mathrm{sc}}(\cdot ,\bm{ y })$ corresponding to the incident field $u^{\mathrm{in}}(\cdot,\bm{ y })=\Phi_{\kappa}(\cdot ,\bm{ y })$ $\bm{ y }\in S_{R}$ and the propagation component $u^{\mathrm{sc}}_{\mathrm{ pr } }(\cdot ,\bm{ y })=-(\Delta_{\cdot }- \kappa^2)u^{\mathrm{ sc } }(\cdot ,\bm{ y })/(2 \kappa^2)$ of the scattered field $u^{\mathrm{sc}}(\cdot ,\bm{ y })$, where $S_R\coloneq \partial B_{R}$ is the measurement curve. In what follows, we address the inverse problems stated below.

      \begin{itemize}

      \item Recover the location and shape of the obstacle $D$  from $u^{\mathrm{sc}}_{\mathrm{ pr } }(\bm{ x } ,\bm{ y })$ for all $\bm{ x }$, $\bm{ y } \in S_{R}$.
        \item  Recover the location and shape of the obstacle $D$  from $u^{\mathrm{sc}}(\bm{ x } ,\bm{ y })$ for all $\bm{ x }$, $\bm{ y } \in S_{R}$.
      \end{itemize}

      The uniqueness of the inverse problem from the near-field multi-static data has been proved for the Dirichlet and Neumann obstacles in \cite{bourgeois_linear_2020}. We refer the reader to \cite{dong_uniqueness_2024,wu_obstacle_2025,zhu_direct_2025} for the uniqueness results associated with far-field data. Based on the near-field data, we can define the near-field operator $\mathcal{N}\colon L^2(S_R)\to L^2(S_R)$ by
      \begin{equation}
        \label{eq:near-operator}
        \mathcal{N} g (\bm{ x })= \int_{ S_{R}  } u^{\mathrm{sc}}(\bm{ x },\bm{ y }) g(\bm{ y }) \,\,{\rm d}s(\bm{ y })
        \quad \mathrm{ for }\ g \in L^{2}(S_R) \ \mathrm{ and } \ \bm{ x }\in S_{R},
\end{equation}
and the propagation near-field operator $\mathcal{N}_{\mathrm{ pr } }\colon L^2(S_R)\to L^2(S_R)$ by
      \begin{equation}
        \label{eq:near-operator-pr}
        \mathcal{N}_{\mathrm{ pr } } g (\bm{ x })= \int_{ S_{R}  } u^{\mathrm{sc}}_{\mathrm{ pr } }(\bm{ x },\bm{ y }) g(\bm{ y }) \,\,{\rm d}s(\bm{ y })
        \quad \mathrm{ for }\ g \in L^{2}(S_R) \ \mathrm{ and } \ \bm{ x }\in S_{R},
      \end{equation}
      where $u^{\mathrm{ sc } }_{\mathrm{ pr } }= -(\Delta_{\bm{ x }}u(\bm{ x },\bm{ y })- \kappa^2 u(\bm{ x },\bm{ y }))/(2 \kappa^2)$ is the propagation component of the scattered field $u^{\mathrm{ sc } }$.
The near-field operators play the similar role of the far-field operator in the factorization method.

\section{Near-field factorization methods}
\label{sec:near-field}
We discuss the near-field factorization methods by establishing the factorizations of the propagation near-field operator for the Dirichlet and Neumann obstacles. To this end, we introduce the OtI operator $\mathcal{T}$. Let $(r_{\bm{ x }},\theta_{\bm{ x }})$ be the polar coordinate of $\bm{ x }\in \mathbb{R}^{2}$. For $\varphi(\bm{ x }) =\frac{1}{\sqrt{ 2\pi R }} \sum_{n \in \mathbb{Z}}\varphi _n e^{\mathrm{ i } n\theta_{\bm{ x }}}$ with $\varphi_n=\frac{1}{\sqrt{2\pi R}}\int_{ S_{R}  }\varphi(\bm{ x }) e^{-\mathrm{ i } n\theta_{\bm{ x }}}\,\,{\rm d} s(\bm{ x })$, the OtI operator $\mathcal{T}\colon L^2(S_R)\to L^2(S_R)$ takes the following form
\begin{equation*}
(\mathcal{T}\varphi) (R,\theta_{\bm{ x }})=- \sum_{n \in \mathbb{Z}}\dfrac{\overline{H^{(1)}_n(\kappa R)} }{H^{(1)}_n(\kappa R)} \varphi_n\frac{ e^{\mathrm{ i } n\theta_{\bm{ x }}}}{\sqrt{ 2\pi R }}.
\end{equation*}

The following lemma collects some properties of the operator $\mathcal{T}$ (see \cite[Lemma 3.6]{yin_near_2016} and \cite{huNearfieldImagingScattering2014}).
\begin{lemma}\label{lem:op-T}
  \begin{itemize}
  \item[(1)] The operator $\mathcal{T}\colon L^2(S_R)\to L^2(S_R)$ is a bounded and linear operator.
  \item[(2)] The operator $\mathcal{T}\colon L^2(S_R)\to L^2(S_R)$ is an isomorphism.
  \item[(3)] $\mathcal{T} (\Phi_{\kappa}(\cdot ,\bm{ y })|_{S_R}) = \overline{\Phi_{\kappa}(\cdot ,\bm{ y })|_{S_R}}$ for $\bm{ y }\in \partial D$.
  \item[(4)] The operator $\mathcal{T}\colon L^2(S_R)\to L^2(S_R)$ can be viewed as the following integral operator
\begin{equation*}
  (\mathcal{T}\varphi)(\bm{ x }) = \int_{S_R} K_\mathcal{T}(\bm{ x },\bm{ y }) \varphi(\bm{ y })\,{\rm d} s(\bm{ y }),\, 
  K_\mathcal{T}(\bm{ x },\bm{ y })\coloneq -\sum_{n \in \mathbb{Z}}\dfrac{\overline{H^{(1)}_n(\kappa R)} }{H^{(1)}_n(\kappa R)}\frac{ e^{\mathrm{ i } n (\theta_{\bm{ x }}-\theta_{\bm{ y }})}}{2\pi R}.
   \end{equation*}
  \end{itemize}
\end{lemma}
If the measurement curve is non-circular, the OtI operator can be constructed by the integral operators and see Section 3.2 in \cite{yin_near_2016}.

We now define the data-to-pattern operator $\mathcal{Q}\colon L^2(S_R)\to L^2(\mathbb{S} )$ for the exterior Helmholtz boundary value problem as follows:
\begin{equation*}
(\mathcal{Q} h)(\hat{\bm x}) = v^{\infty}\quad  \mathrm{ for }\ h \in  L^{2}(S_R)\ \mathrm{ and }\ \hat{\bm x} \in  \mathbb{S},
\end{equation*}
where $v^{\infty}$ is the far-field pattern of $v$ and $v$ is the unique solution to the following exterior boundary value problem
\begin{align*}
  \Delta v + \kappa^{2}v & =0 \quad \mathrm{ in }\  \mathbb{R}^2\setminus \overline{B_{R}},\\
  v &= h \quad \mathrm{on}\  S_R,\\
  	\lim\limits_{r\to\infty}\sqrt{r}\left(\frac{\partial v}{\partial r}
	-\mathrm{i}\kappa v\right)&=0\quad r=| \bm{ x } |.
\end{align*}
 The representation of the operator $\mathcal{Q}$ is given by
\begin{equation*}
  (\mathcal{Q} h)(\hat{\bm{ x }})= \int_{ S_R } K_\mathcal{Q}(\hat{\bm x},\bm{ y })h(\bm{ y }) \,{\rm d} s(\bm{ y }), \quad
K_{\mathcal{Q}}(\hat{\bm x},\bm{ y }) \coloneq \frac{2}{\pi R} \sum_{n \in \mathbb{Z} } \dfrac{(-\mathrm{ i } )^{n+1} }{ H^{(1)}_n(\kappa R  )} e^{\mathrm{ i } n (\theta_{\hat{\bm x}}-\theta_{\bm{ y }})}.
 \end{equation*}

 \subsection{Dirichlet boundary condition}
\subsubsection{Factorization method with the OtI operator}
 To derive the factorization of the propagation near-field operator $N_{\mathrm{ pr } }$ for the Dirichlet problem, we begin by introducing the solution operator $G_{\mathrm{ Dir } }\colon H^{3/2}(\partial D)\times H^{1/2}(\partial D)\to L^2(S_R)$ by
 \begin{equation*}
G_{\mathrm{ Dir } }
\begin{pmatrix}
  f_1\\ f_2
\end{pmatrix}
= w_{\mathrm{ pr } }|_{S_R} \quad \mathrm{ for }\
\begin{pmatrix}
  f_1\\ f_2
\end{pmatrix} \in  H^{3/2}(\partial D)\times H^{1/2}(\partial D),
 \end{equation*}
 where $w_{\mathrm{ pr } }=-(\Delta w -\kappa^{2 }w)/(2 \kappa^2)$ and $w$ is the solution of \eqref{eq:gbvp-1}-\eqref{eq:gbvp-3} with $(w,\partial w)=(f_1,f_2)$. It is clear that the kernel of the operator $G_{\mathrm{ Dir } }$ is non-trivial. To characterize the kernel, we introduce the Dirichlet-to-Neumann mapping $\Lambda_{\mathrm{ e } }\colon H^{3/2}(\partial D)\to H^{1/2}(\partial D)$ for the modified Helmholtz equation, which is defined as $\Lambda_{\mathrm{ e } } f = \partial _{\bm{ n }}v$, where $v \in  H^{2}(D^c)$ satisfies the following exterior boundary value 
 \begin{align*}
   \Delta v - \kappa^{2} v &= 0 \quad \mathrm{ in } \ D^c,\\
   v&= f \quad \mathrm{ on } \ \partial D.
 \end{align*}

 We summarize some properties of the operator $G_{\mathrm{ Dir } }$.
 \begin{lemma}\label{lem:GD}
   \begin{itemize}
   \item[(1)] $G_{\mathrm{ Dir}}\colon H^{3/2}(\partial D)\times H^{1/2}(\partial D)\to L^2(S_R)$ is a linear and bounded operator.
   \item[(2)] $G_{\mathrm{ Dir}}\colon H^{3/2}(\partial D)\times H^{1/2}(\partial D)\to L^2(S_R)$ is compact and has dense range in $L^2(S_R)$.
     \item[(3)] The kernel of $G_{\mathrm{ Dir } }$ is given by $\mathrm{ Ker } (G_{\mathrm{ Dir } })=\{(f,\Lambda_{\mathrm{ e } }f)^{\top}\colon f \in H^{3/2}(\partial D) \}$.
   \end{itemize}
 \end{lemma}
 \begin{proof}
(1) It is obvious that $G_{\mathrm{ Dir } }\colon H^{3/2}(\partial D)\times H^{1/2}(\partial D)\to L^2(S_R)$ is a linear operator by the superposition principle. Given $(f_{1},f_2) \in  H^{3/2}(\partial D)\times H^{1/2}(\partial D)$, there exists a unique solution $v \in H^{2}_{\mathrm{ loc } }(D^c)$ satisfying  \eqref{eq:gbvp-1}-\eqref{eq:gbvp-3} with $(w,\partial_{\bm{n} }  w)=(f_1,f_2)$. Without loss of generality, we assume that $\overline{D} \subset B_{\frac{1}{2}R}$ holds. The well-posedness of the direct problem  \eqref{eq:gbvp-1}-\eqref{eq:gbvp-3} implies that there exists a constant $C>0$ such that
     \begin{equation*}
\| v \|_{H^{2}(B_{3R}\setminus\overline{D})} \leq C (  \| f_1 \|_{H^{3/2}(\partial D)}+ \| f_{2} \|_{H^{1/2}(\partial D)}).
     \end{equation*}
Then 
\begin{align*}
  \| v_{\mathrm{ pr } } \|_{L^{2}(B_{3R}\setminus\overline{D})}
  &=   \|-(\Delta v - \kappa^2)/(2 \kappa^2) \|_{L^{2}(B_{3R}\setminus\overline{D})}\\
 & \leq C (  \| f_1 \|_{H^{3/2}(\partial D)}+ \| f_{2} \|_{H^{1/2}(\partial D)}).
\end{align*}
Noting that $v_{\mathrm{ pr } }$ satisfies the Helmholtz equation in $D^c$, we have
\begin{equation*}
    \| v_{\mathrm{ pr } } \|_{H^{2}(B_{2R}\setminus\overline{B_{\frac{1}{2}R}})}
 \leq  \| v_{\mathrm{ pr } } \|_{L^{2}(B_{3R}\setminus\overline{D})}
  \leq C (  \| f_1 \|_{H^{3/2}(\partial D)}+ \| f_{2} \|_{H^{1/2}(\partial D)}),
\end{equation*}
according to the interior elliptic regularity estimate. This together with the trace theorem gives 
\begin{equation*}
    \| v_{\mathrm{ pr } } \|_{L^{2}(S_{R})}
  \leq C (  \| f_1 \|_{H^{3/2}(\partial D)}+ \| f_{2} \|_{H^{1/2}(\partial D)}).
\end{equation*}
So $G_{\mathrm{ Dir } }$ is a bounded operator and the first assertion is proved.

(2) As shown in the preceding proof, the compactness of $G_{\mathrm{ Dir } }$ is an immediate consequence of interior elliptic regularity. 
It remains to show that $\mathrm{ Ran } (G_{\mathrm{ Dir } })$ is dense in $L^2(S_R)$.
Let $B$ be a bounded and Lipschitz domain such that $\overline{B}\subset D$ and $\mathbb{R}^2\setminus \overline{B}$ is connected. For $f \in H^{1/2}(\partial B)$, define $G_{\mathrm{ acous } }\colon H^{1/2}(\partial B)\to L^{2}(S_{R})$ by $G_{\mathrm{ acous } }f=v|_{S_{R}}$, where $v$ satisfies  the exterior boundary value problem
\begin{align}
  \label{eq:helmholtz-1}
  \Delta v + \kappa^{2}v & =0 \quad \mathrm{ in }\  \mathbb{R}^2\setminus \overline{B},\\
   \label{eq:helmholtz-2}
  v &= f \quad \mathrm{ on }\ \partial B ,\\
   \label{eq:helmholtz-3}
  	\lim\limits_{r\to\infty}\sqrt{r}\left(\frac{\partial v}{\partial r}
	-\mathrm{i}\kappa v\right)&=0\quad r=| \bm{ x } |.
\end{align}
Next, we establish the denseness of $\mathrm{ Ran } (G_{\mathrm{ acous } })$  in $L^{2}(S_R)$. We claim that for $g \in L^{2}(S_R)$, $G_{\mathrm{acous } }^{\top}g= \partial_{\bm{n} } \tilde{v}|_{\partial B}$, where $\tilde{v}$ satisfies
\begin{align*}
  \Delta \tilde{v} + \kappa^{2} \tilde{v}  & =0 \quad \mathrm{ in }\  \mathbb{R}^2\setminus (\overline{B}\cup S_R),\\
 \partial_{\bm{n} } \tilde{v}|_- - \partial_{\bm{n} } \tilde{v}|_+  &= g \quad \mathrm{ on }\ S_R ,\\
  \tilde{v}  &= 0 \quad \mathrm{ on }\ \partial B ,\\
  	\lim\limits_{r\to\infty}\sqrt{r}\left(\frac{\partial \tilde{v}}{\partial r}
	-\mathrm{i}\kappa \tilde{v}\right)&=0\quad r=| \bm{ x } |.
\end{align*}
Using the jump relation of $\partial_{\bm{n} } \tilde{v}$ across $S_R$ and applying the Green formula in $B_{R}\setminus \overline{B}$ give rise to
\begin{align*}
 & \int_{S_{R}} G_{\mathrm{ acous } }f g \,\,{\rm d}s
  =  \int_{ S_{R}  }v ( \partial_{\bm{n} } \tilde{v}|_- - \partial_{\bm{n} } \tilde{v}|_+ )\,\,{\rm d}s
 =  \int_{ S_{R}  }\big( v \partial_{\bm{n} } \tilde{v}|_{-}-\tilde{v} \partial_{\bm{n} }v \big)  \,\,{\rm d}s\\
  =& \int_{ \partial B }\big( v \partial_{\bm{n} } \tilde{v} - \tilde{v} \partial_{\bm{n} }v \big)  \,\,{\rm d}s
=   \int_{ \partial B  } f \partial_{\bm{n} } \tilde{v} \,\,{\rm d}s
   =  \int_{ \partial B  } f G_{\mathrm{ acous } }^{\top}g \,\,{\rm d}s,
\end{align*}
where we use
\begin{equation*}
 \int_{ S_{R}  }\big( v \partial_{\bm{n} } \tilde{v}|_{+}-\tilde{v} \partial_{\bm{n} }v \big)  \,\,{\rm d}s = 0.
\end{equation*}
Suppose that  $ G_{\mathrm{ acous } }^{\top}g=0$ holds for some $g \in L^{2}(S_R)$. By the unique continuation principle we have $\tilde{v}=0$ in $B_{R}\setminus \overline{D}$. Moreover,  the uniqueness of the problem \eqref{eq:helmholtz-1}-\eqref{eq:helmholtz-3} implies $\tilde{v}=0$ in $\mathbb{R}^{2}\setminus \overline{B_{R}}$. Then applying the jump relation  of $\partial_{\bm{n} } \tilde{v}$  across $S_{R}$ yields $g=0$. Hence $\mathrm{ Ran } (G_{\mathrm{ acous } })$ is dense  in $L^{2}(S_R)$. 
To prove the denseness of  $\mathrm{ Ran } (G_{\mathrm{ Dir } })$  in $L^{2}(S_R)$, it suffices to prove $\mathrm{ Ran } (G_{\mathrm{ acous } })\subset \mathrm{ Ran } (G_{\mathrm{Dir } })$. Note that if $v$ satisfies \eqref{eq:helmholtz-1}-\eqref{eq:helmholtz-3}, then   $(v,\partial_{\bm{n} } v)^{\top}|_{\partial D}\in H^{3/2}(\partial D)\times H^{1/2}(\partial D)$ and $v \in H^{2}_{\mathrm{ loc } }(D^c)$ because of interior elliptic regularity. Since $v$ satisfies the biharmonic wave equation in $D^c$, we have $v|_{S_R}= G_{\mathrm{ Dir } }(v,\partial_{\bm{n} } v)^{\top}|_{\partial D} \in  \mathrm{ Ran } (G_{\mathrm{Dir } })$, which implies 
$\mathrm{ Ran } (G_{\mathrm{ acous } })\subset \mathrm{ Ran } (G_{\mathrm{Dir } })$.
Thus the denseness of $ \mathrm{ Ran } (G_{\mathrm{Dir } })$ follows from that of $\mathrm{ Ran } (G_{\mathrm{ acous } })$.

(3) Let $(f_1,f_2)\in \mathrm{ Ker } (G_{\mathrm{ Dir } })$. Then $v_{\mathrm{ pr } }=0$ on $S_R$, where $v_{\mathrm{ pr } }$ is the propagation part of $v$ and $v$ is the solution of the problem \eqref{eq:helmholtz-1}-\eqref{eq:helmholtz-3} with  $(v,\partial_{\bm{n} }  v)=(f_1,f_2)$. Since $v_{\mathrm{ pr } }$ is the solution of the Helmholtz equation satisfying the Sommerfeld radiation condition, $v_{\mathrm{ pr } }=0$ in $\mathbb{R}^{2}\setminus \overline{B_{R}}$. Hence by the unique continuation principle, we obtain that $v_{\mathrm{ pr } }$ vanishes in $D^{c}$. It follows that $v=v_{\mathrm{ ev } }$, where $v_{\mathrm{ ev } }=(\Delta v + \kappa^2 v)/(2 \kappa^{2})$ is the evanescent component of $v$, and $(f_1,f_2)^{\top}=(v_{\mathrm{ ev } },\partial_{\bm{n} }v_{\mathrm{ ev } } )^{\top}|_{\partial D} \in  \{(f,\Lambda_{\mathrm{ e } }f)^{\top}\colon f \in H^{3/2}(\partial D) \}$.

Let $(f_1,f_2)^{\top}\in  \{(f,\Lambda_{\mathrm{ e } }f)^{\top}\colon f \in H^{3/2}(\partial D) \}$. There exists $v \in H^{2}(D^c)$ satisfying the modified Helmohltz equation in $D^c$ with $f=f_1$ such that $f_2=\partial_{\bm{n}} v|_{\partial D}$. Observing that $v$ is also the solution of the problem \eqref{eq:gbvp-1}-\eqref{eq:gbvp-3} with $(v,\partial_{\bm{n} }v )|_{\partial D}=(f_1,f_2)$ and $v_{\mathrm{ pr } }=0$ in $D^c$, we find that $(f_1,f_2)\in \mathrm{ Ker } (G_{\mathrm{ Dir } })$. Therefore, this completes the proof.
 \end{proof}

 \begin{theorem}\label{thm:ran-GD}
   For $\bm{ z }\in B_{R}$, $\Phi_{\kappa}(\cdot ,\bm{ z })|_{S_R} \in \mathrm{ Ran } (G_{\mathrm{ Dir } })$ if and only if $\bm{ z }\in \overline{D}$.
 \end{theorem}
 \begin{proof}
   Let $\bm{ z }\in \overline{D}$. Then $(\mathbb{G}(\cdot ,\bm{ z })|_{\partial D},\partial_{\bm{n} } \mathbb{G}(\cdot ,\bm{ z })|_{\partial D} )^{\top} \in  H^{3/2}(\partial D)\times H^{1/2}(\partial D)$ and $\Phi_{\kappa}(\cdot ,\bm{ z })|_{S_R} = -2 \kappa^{2}G_{\mathrm{ Dir } }(\mathbb{G}(\cdot ,\bm{ z })|_{\partial D},\partial_{\bm{n} } \mathbb{G}(\cdot ,\bm{ z })|_{\partial D} )^{\top}$.

   Let  $\bm{ z }\in D^c$. Suppose to the contrary that there exists $f_1\in  H^{3/2}(\partial D)$ and $f_2 \in  H^{1/2}(\partial D)$ such that   $\Phi_{\kappa}(\cdot ,\bm{ z })|_{S_R} = G_{\mathrm{ Dir } }(f_1,f_2 )^{\top}$.  Denote by $v$ the solution of the problem \eqref{eq:gbvp-1} and \eqref{eq:gbvp-3} with $(v,\partial_{\bm{n} } v)=(f_1,f_2)$. Then $v_{\mathrm{ pr } }=\Phi_{\kappa}(\cdot ,\bm{ z })$ on $S_R$, where $v_{\mathrm{ pr } }$ is the propagation component of $v$. It is obvious that $v_{\mathrm{ pr } }$ and $\Phi_{\kappa}(\cdot ,\bm{ z })$ both solve the Helmholtz  equation in $\mathbb{R}^2\setminus \overline{B_{R}}$ and satisfy the Sommerfeld radiation condition. Hence $v_{\mathrm{ pr } }$ is indeed $\Phi_{\kappa}(\cdot ,\bm{ z })$ in $\mathbb{R}^{2}\setminus \overline{B_{R}}$. By the unique continuation principle, we have $v_{\mathrm{ pr } }= \Phi_{\kappa}(\cdot ,\bm{ z })$ in $\mathbb{R}^{2}\setminus (\overline{D}\cup {\bm z})$. This is a contradiction since $v_{\mathrm{ pr } }$ is smooth whereas $\Phi_{\kappa}(\cdot ,\bm{ z })$ is singular at $\bm{ x }=\bm{ z }$.
 
 \end{proof}

Next, we introduce  $\mathcal{S}_{\mathrm{ Dir } }\colon H^{-3/2}(\partial D)\times H^{-1/2}(\partial D)\to H^{3/2}(\partial D)\times H^{1/2}(\partial D)$ by
\begin{equation}
	\label{eq:op-s}
	\displaystyle
	\mathcal{S}_{{\rm Dir}}\begin{pmatrix} \tau \\ \sigma \end{pmatrix} ({\bm x})
	\coloneqq \begin{pmatrix}    \displaystyle
		\int_{ \partial D  } \left(  \mathbb{G}(\bm{ x },\bm{ y }) \tau(\bm{ y }) + \dfrac{\partial  \mathbb{G}(\bm{ x },\bm{ y })}{\partial \bm{ n }(\bm{ y})} \sigma(\bm{ y })\right) \,\,{\rm d}  s(\bm{ y }) \\[5mm]
		\displaystyle
		\dfrac{\partial }{\partial \bm{ n }(\bm{ x })}
		\int_{ \partial D  } \left(  \mathbb{G}(\bm{ x },\bm{ y }) \tau(\bm{ y }) + \dfrac{\partial  \mathbb{G}(\bm{ x },\bm{ y })}{\partial \bm{ n }(\bm{ y})} \sigma(\bm{ y })\right) \,\,{\rm d} s(\bm{ y })
	\end{pmatrix},
\end{equation}
for $(\tau,\sigma)^{\top}\in H^{-3/2}(\partial D)\times H^{-1/2}(\partial D)$ and $\bm{ x }\in \partial D$, which can be used to establish a symmetric factorization of $\mathcal{T}\mathcal{N}_{\mathrm{ pr } }$.

\begin{theorem}\label{thm:TND}
  It holds that
  \begin{equation*}
\mathcal{T} \mathcal{N}_{\mathrm{ pr } } =2 \kappa^2\mathcal{ G}_{\mathrm{ Dir } }\mathcal{S}_{\mathrm{ Dir } }^{*} \mathcal{ G}_{\mathrm{ Dir } }^{*},
  \end{equation*}
where $\mathcal{T}$, $\mathcal{N}_{\mathrm{ pr } }$, $\mathcal{S}_{\mathrm{ Dir } }$ and $G_{\mathrm{ Dir } }$ are defined above, and $\mathcal{ G}_{\mathrm{ Dir } }=\mathcal{T}G_{\mathrm{ Dir } }$.
\end{theorem}
\begin{proof}
  We start by defining the incident operator $H_{\mathrm{ Dir } }\colon L^2(S_R)\to  H^{3/2}(\partial D)\times H^{1/2}(\partial D)$ as
  \begin{equation*}
    (H_{\mathrm{ Dir } }g)(\bm{ x }) =
    \begin{pmatrix}     \displaystyle
      \int_{S_R} \Phi_{\kappa}(\bm{ x },\bm{ y }) g(\bm{ y }) \,\,{\rm d}s(\bm{ y })\\
      \displaystyle
      \partial_{\bm{n}(\bm{ x })} \int_{S_{R}} \Phi_{\kappa}(\bm{ x },\bm{ y }) g(\bm{ y }) \,\,{\rm d}s(\bm{ y })
    \end{pmatrix} \quad \mathrm{ for } \ g \in L^{2}(S_{R}), \ \bm{ x }\in \partial D.
  \end{equation*}
  By the linearity of the direct problem \eqref{eq:gbvp-1}-\eqref{eq:gbvp-3}, we deduce that $\mathcal{N}_{\mathrm{ pr } }=-G_{\mathrm{ Dir } }H_{\mathrm{ Dir } }$. It is clear that the adjoint of $H_{\mathrm{ Dir } }$ is given by
  \begin{equation*}
    H_{\mathrm{ Dir } }^{*}
    \begin{pmatrix}
      \tau \\ \sigma
    \end{pmatrix}(\bm{ x })
    = \int_{ \partial D  }\big\{ \overline{\Phi_{\kappa}(\bm{ x } ,\bm{ y })}\tau(\bm{ y })+ \dfrac{\partial \overline{\Phi_{\kappa}(\bm{ x } ,\bm{ y })} }{\partial\bm{n}(\bm{ y }) }\sigma(\bm{ y }) \big\} \,\,{\rm d}s(\bm{ y }) 
  \end{equation*}
  for   $ (\tau, \sigma)^{\top} \in  H^{-3/2}(\partial D)\times H^{-1/2}(\partial D)$ and  $\bm{ x }\in  S_{R}$. 
  Using Lemma \ref{lem:op-T}, we have $H_{\mathrm{ Dir } }^{*}= \mathcal{T} H_{\mathrm{ Dir } }^{\top}$, where $H_{\mathrm{ Dir } }^{\top}$ is defined as
    \begin{equation*}
    H_{\mathrm{ Dir } }^{\top}
    \begin{pmatrix}
      \tau \\ \sigma
    \end{pmatrix}(\bm{ x })
    = \int_{ \partial D  }\big\{ \Phi_{\kappa}(\bm{ x } ,\bm{ y })\tau(\bm{ y })+ \dfrac{\partial \Phi_{\kappa}(\bm{ x } ,\bm{ y }) }{\partial\bm{n}(\bm{ y }) }\sigma(\bm{ y }) \big\} \,\,{\rm d}s(\bm{ y }) 
  \end{equation*}
    for   $ (\tau, \sigma)^{\top} \in  H^{-3/2}(\partial D)\times H^{-1/2}(\partial D)$ and  $\bm{ x }\in  S_{R}$. 
  Observing that $ H_{\mathrm{ Dir } }^{\top} (\tau,\sigma)^{\top}=v_{\mathrm{ pr } }$, where $v_{\mathrm{ pr } }$ is the propagation component of $v$ and $v$ is defined as
    \begin{equation*}
 v(\bm{ x })
    =-2 \kappa^2 \int_{ \partial D  }\big\{\mathbb{G}(\bm{ x } ,\bm{ y })\tau(\bm{ y })+ \dfrac{\partial \mathbb{G}(\bm{ x } ,\bm{ y }) }{\partial\bm{n}(\bm{ y }) }\sigma(\bm{ y }) \big\} \,\,{\rm d}s(\bm{ y }) \quad \mathrm{ for }  \ \bm{ x }\in  D^{c}. 
  \end{equation*}
It follows from the definitions of $G_{\mathrm{ Dir } }$ and $\mathcal{S}_{\mathrm{ Dir } }$ that $ H_{\mathrm{ Dir } }^{\top} (\tau,\sigma)^{\top}=  G_{\mathrm{ Dir }}(v,\partial_{\bm{n} } v)^{\top}=-2 \kappa^2 G_{\mathrm{ Dir }}\mathcal{S}_{\mathrm{ Dir } }(\tau,\sigma)^{\top}$. So $ H_{\mathrm{ Dir } }^{\top}= -2 \kappa^2 G_{\mathrm{ Dir }}\mathcal{S}_{\mathrm{ Dir } }$, which yields $ H_{\mathrm{ Dir } }^{*}= -2 \kappa^2 \mathcal{G}_{\mathrm{ Dir }}\mathcal{S}_{\mathrm{ Dir } }$ and thus $ H_{\mathrm{ Dir } }= -2 \kappa^2 \mathcal{S}_{\mathrm{ Dir } }^{*}\mathcal{G}_{\mathrm{ Dir }}^{*}$. Consequently, we derive that $\mathcal{T}\mathcal{N}_{\mathrm{ pr } }=-\mathcal{T} G_{\mathrm{ Dir } } H_{\mathrm{ Dir } }= 2 \kappa^2 \mathcal{G}_{\mathrm{ Dir }}\mathcal{S}_{\mathrm{ Dir } }^{*}\mathcal{G}_{\mathrm{ Dir }}^{*}$.
\end{proof}

With help of Lemmas \ref{lem:op-T} and \ref{lem:GD} and Theorem \ref{thm:ran-GD}, we can show the properties of the operator $\mathcal{G}_{\mathrm{ Dir } }$.
\begin{theorem}\label{thm:GD}
  \begin{itemize}
  \item[(1)] The operator  $\mathcal{G}_{\mathrm{ Dir } }$ is compact and has dense range.

    \item[(2)] For $\bm{ z }\in  B_R$,  $\overline{\Phi_{\kappa}(\cdot ,\bm{ z })}|_{S_R} \in \mathrm{ Ran } (\mathcal{G}_{\mathrm{ Dir } })$ if and only if $\bm{ z }\in \overline{D}$.
  \end{itemize}
\end{theorem}
\begin{proof}
  (1) The compactness of $\mathcal{G}_{\mathrm{ Dir } }$  is a direct consequence of the compactness of $G_{\mathrm{ Dir } }$ and the boundedness of $\mathcal{T}$. By the invertibility of the operator $\mathcal{T}$ and the denseness of $\mathrm{ Ran } (G_{\mathrm{ Dir } })$, the operator  $\mathcal{G}_{\mathrm{ Dir } }$  has a dense range.
  
  (2) It follows from Lemma \ref{lem:op-T}  that  $\overline{\Phi_{\kappa}(\cdot ,\bm{ z })}\in \mathrm{ Ran } (\mathcal{G}_{\mathrm{ Dir } })$ is equivalent with $\Phi_{\kappa}(\cdot ,\bm{ z })\in \mathrm{ Ran } (G_{\mathrm{ Dir } })$, which together with Theorem \ref{thm:ran-GD} yields the assertion.
\end{proof}

To show the properties of the operator $\mathcal{S}_{\mathrm{ Dir } }$, we introduce the following clamped transmission eigenvalue problem: determine $(v,w)\in H^{1}(D^c)\times H^1(D)$ such that
\begin{equation}
	\label{eq:clamped}
	\begin{aligned}
		\Delta v - \kappa^2 v & = 0   \quad \mathrm{ in } ~ D^{\rm c}, \\
		\Delta w + \kappa^2 w& = 0   \quad \mathrm{ in } ~ D, \\
		(v+w, \partial _{\bm{ n }} v +\partial _{\bm{ n }}  w)  & = {\bm 0}  \quad \mathrm{ on } ~ \partial D.
	\end{aligned}
\end{equation}
Furthermore, $v$ decays exponentially as $| \bm{ x } | \to \infty$. Wavenumbers $\kappa$ for which \eqref{eq:clamped} admits a nontrivial solution, are called clamped transmission eigenvalues.

Let  $\tilde{\mathbb{G}}(\bm{ x },\bm{ y })=\{ H^{(1)}_0( e^{\frac{{\rm i}3\pi}{4}}|\bm{ x }-\bm{ y }|) - H^{(1)}_0( e^{\frac{{\rm i}\pi}{4}}|\bm{ x }-\bm{ y }|)\}/8$. According to \eqref{eq:op-s}, we can define $\tilde{\mathcal{S}}_{\mathrm{ Dir } }$ with $\mathbb{G}$ replaced by $\widetilde{\mathbb{G}}$. It is clear that  $\tilde{\mathcal{S}}_{\mathrm{ Dir } }$ is a linear and bounded operator from $ H^{-3/2}(\partial D)\times H^{-1/2}(\partial D)$ into $H^{3/2}(\partial D)\times H^{1/2}(\partial D)$. Now we are at a position to state the properties of  $\mathcal{S}_{\mathrm{ Dir } }$ (see \cite[Theorem 3.7]{zhuFactorizationMonotonicityMethods2026}).
\begin{theorem}\label{thm:SD}
  \begin{itemize}
  \item[(1)]  The operator $\mathcal{S}_{{\rm Dir}}$ is an isomorphism if $\kappa$ is not a fourth root of a Dirichlet eigenvalue of the bi-Laplacian operator $\Delta^2$ in $D$.
		\item[(2)]  $\mathrm{Im}\, \left\langle
		\begin{pmatrix} \tau\\ \sigma\end{pmatrix},
		\mathcal{S}_{{\rm Dir}} \begin{pmatrix} \tau\\ \sigma \end{pmatrix}
		\right\rangle >0$  for all   $\begin{pmatrix} \tau\\ \sigma\end{pmatrix} \in \overline{{\rm Ran}(\mathcal{G}_{{\rm Dir}}^{*})}$ with $\begin{pmatrix} \tau\\ \sigma \end{pmatrix}\neq \bm{ 0 }$ if $\kappa$ is not a clamped transmission eigenvalue.
		
		\item[(3)] $- \tilde{\mathcal{S}}_{{\rm Dir}}$ is self-adjoint and  positive coercive.
		
		\item[(4)]  $\mathcal{S}_{{\rm Dir}} - \tilde{\mathcal{S}}_{{\rm Dir}}$ is compact.
  \end{itemize}
\end{theorem}

Combining Theorem \ref{thm:TND}, \ref{thm:GD} and \ref{thm:SD}, we apply the factorization method to recover the Dirichlet obstacle from the propagation component of the near-field measurement data.
\begin{theorem}\label{thm:reconstrucion-d-1}
  Assume that $\kappa$ is not a clamped transmission eigenvalue. Let  $\phi^{(1)}_{\bm{ z }}(\cdot )=\overline{\Phi_{\kappa}(\cdot ,\bm{ z })}$ and  $(\lambda_{1,j},\psi_{1,j})_{j \in \mathbb{N}}$ be the eigensystem of the operator $(\mathcal{T}\mathcal{N}_{\mathrm{ pr } })_{\#}= |\mathrm{ Re }(\mathcal{T}\mathcal{N}_{\mathrm{ pr } }) | + | \mathrm{ Im }(\mathcal{T}\mathcal{N}_{\mathrm{ pr } }) |$. Then for $\bm{ z }\in  B_{R}$
  \begin{equation*}
\bm{ z }\in  \overline{D} \iff  \Big\{ \sum\limits_j \dfrac{|(\phi^{(1)}_{\bm{ z }} ,\psi_{1,j})_{L^{2}(S_{R})} |^2 }{| \lambda_{1,j} | }     \Big\}^{-1}>0.
  \end{equation*}
\end{theorem}

\subsubsection{Factorization method with the data-to-pattern operator}
By  the data-to-pattern operator $\mathcal{Q}$, also referred to as the far-field transformation and and widely used in direct sampling methods and factorization methods \cite{harris2022DirectSamplingMethods,harris_factorization_2026,ozochiawaeze2026FactorizationMethodClamped},  we relate  the propagation component of the near-field data to the far-field data and propose another near-field factorization method.  

Define the operator $\mathcal{R}\colon L^2(\mathbb{S} )\to L^2(\mathbb{S} )$ by
\begin{equation*}
(\mathcal{R} \phi)(\hat{\bm{ x }} )= \phi(-\hat{\bm{ x }} )\quad \mathrm{ for }\ \phi \in L^{2}(\mathbb{S} )\ \mathrm{ and }  \ \hat{\bm{ x }} \in \mathbb{S}.
\end{equation*}
Note that the operator $\mathcal{R}$ is an unitary operator, \emph{i.e.,} $\mathcal{R}^{*}\mathcal{R}=\mathcal{R}\mathcal{R}^{*}=I$. Using Fourier series, $\mathcal{R}$ can be viewed as an integral operator:
\begin{equation*}
(\mathcal{R}\phi)(\hat{\bm{ x }} ) = \int_{ \mathbb{S}   } K_{\mathcal{R}}(\hat{\bm{ x }} ,\bm{ d }) \phi (\bm{ d }) \,\,{\rm d}s(\bm{ d }),
\quad
 K_{\mathcal{R}}(\hat{\bm{ x }} ,\bm{ d })\coloneq \frac{1}{2\pi} \sum_{n \in \mathbb{Z}}e^{\mathrm{ i } n (\theta_{\hat{\bm{ x }}}-\theta_{\bm{ d }}+\pi)}.
\end{equation*}

Let us recall reciprocity relations for the direct scattering of biharmonic waves. Denote by $u^{\mathrm{ sc } }(\bm{ x },\bm{ d })$  the solution of the problem \eqref{eq:bvp-1}-\eqref{eq:bvp-3} with $u^{\mathrm{ in } }(\bm{ x },\bm{ d })=e^{{\mathrm{ i } \kappa \bm{ x }\cdot \bm{ d }}}$, where $\bm{ d }\in \mathbb{S} $  is the incident direction. Let $u(\bm{ x },\bm{ d })=u^{\mathrm{ sc } }(\bm{ x },\bm{ d })+u^{\mathrm{ in } }(\bm{ x },\bm{ d })$ be the total field and $u^{\infty}(\hat{\bm{ x }},\bm{ d })$ be the far-field pattern of  $u^{\mathrm{ sc } }(\bm{ x },\bm{ d })$.

\begin{lemma}[Lemma 4.2 in \cite{zhu_direct_2025}]\label{lem:reciprocity-mixed}
Let $D$ be the obstacle on whose boundary $\partial D$ either the Dirichlet or the Neumann boundary condition is imposed.  Then we have
  \begin{equation*}
u^{\infty}(-\bm{ d },\bm{ x })=u_{\mathrm{ pr } }^{\mathrm{ sc } }(\bm{ x },\bm{ d })\quad \bm{ x }\in D^{c},\ \bm{ d }\in \mathbb{S} ,
\end{equation*}
where $u_{\mathrm{ pr } }^{\mathrm{ sc } }=-(\Delta_{\bm{ x }} u^{\mathrm{ sc } }-\kappa^2u^{\mathrm{ sc } })/(2 \kappa^2)$.
\end{lemma}

\begin{lemma}\label{lem:reciprocity-p-p}
  Let $D$ be the obstacle on whose boundary $\partial D$ either the Dirichlet or the Neumann boundary condition is imposed.   Then we have
  \begin{equation*}
u^{\infty}(\hat{\bm{ x }} ,\bm{ d })= u^{\infty}(-\bm{ d },-\hat{\bm{ x }} ).
  \end{equation*}
\end{lemma}
\begin{proof}
  For the case of the Dirichlet boundary condition, we refer to \cite{wu_obstacle_2025}.

  By the  representation of the far-field pattern  (see Lemma 2.2 in \cite{zhu_direct_2025}), we obtain
  \begin{align*}
    u^{\infty}(\hat{\bm{ x }} ,\bm{ d })
    & = -\frac{1}{2 \kappa^{2}} \int_{ \partial D  }\Big\{  \big(  e^{-\mathrm{i}\kappa\hat{\bm x}\cdot \bm{y}}N_{\bm{y}} u^{\mathrm{ sc } }(\bm{ y } ,\bm{ d })
                           + (\partial_{\bm{n}(\bm{y})}e^{-\mathrm{i}\kappa\hat{\bm x}\cdot \bm{y}})  M_{\bm{y}}  u^{\mathrm{ sc } }(\bm{ y } ,\bm{ d })\big) \\
             & \qquad\qquad\quad   - \big( (N_{\bm{y}}e^{-\mathrm{i}\kappa\hat{\bm x}\cdot \bm{y}})    u^{\mathrm{ sc } }(\bm{ y } ,\bm{ d })
                    + (M_{\bm{y}}e^{-\mathrm{i}\kappa\hat{\bm x}\cdot \bm{y}})  \partial_{\bm{n}(\bm{y})} u^{\mathrm{ sc } }(\bm{ y } ,\bm{ d }) \big)
                      \Big\} \,\,{\rm d}s(\bm{ y })
  \end{align*}
  and
    \begin{align*}
    u^{\infty}(-\bm{ d },-\hat{\bm{ x }})
    & = -\frac{1}{2 \kappa^{2}} \int_{ \partial D  }\Big\{  \big(  e^{\mathrm{i}\kappa\bm{ d }\cdot \bm{y}}N_{\bm{y}} u^{\mathrm{ sc } }(\bm{ y } ,-\hat{\bm{ x }})
                           + (\partial_{\bm{n}(\bm{y})}e^{\mathrm{i}\kappa \bm{ d }\cdot \bm{y}})  M_{\bm{y}}  u^{\mathrm{ sc } }(\bm{ y } ,-\hat{\bm{ x }})\big) \\
             & \qquad\quad   - \big( (N_{\bm{y}}e^{\mathrm{i}\kappa \bm{ d }\cdot \bm{y}})    u^{\mathrm{ sc } }(\bm{ y } ,-\hat{\bm{ x }})
                    + (M_{\bm{y}}e^{\mathrm{i}\kappa \bm{ d }\cdot \bm{y}})  \partial_{\bm{n}(\bm{y})} u^{\mathrm{ sc } }(\bm{ y },-\hat{\bm{ x }} ) \big)
                      \Big\} \,\,{\rm d}s(\bm{ y }).
    \end{align*}
    The Green formula and the radiation condition yield
    \begin{align*}
     0 & =  -\frac{1}{2 \kappa^{2}} \int_{ \partial D  }\Big\{  \big(  e^{-\mathrm{i}\kappa\hat{\bm x}\cdot \bm{y}}N_{\bm{y}}  e^{\mathrm{i}\kappa\bm{ d }\cdot \bm{y}}
                           + (\partial_{\bm{n}(\bm{y})}e^{-\mathrm{i}\kappa\hat{\bm x}\cdot \bm{y}})  M_{\bm{y}}  e^{\mathrm{i}\kappa\bm{ d }\cdot \bm{y}}\big) \\
             & \qquad\qquad\quad   - \big( (N_{\bm{y}}e^{-\mathrm{i}\kappa\hat{\bm x}\cdot \bm{y}})     e^{\mathrm{i}\kappa\bm{ d }\cdot \bm{y}}
                    + (M_{\bm{y}}e^{-\mathrm{i}\kappa\hat{\bm x}\cdot \bm{y}})  \partial_{\bm{n}(\bm{y})}  e^{\mathrm{i}\kappa\bm{ d }\cdot \bm{y}} \big)
                      \Big\} \,\,{\rm d}s(\bm{ y })
    \end{align*}
    and
      \begin{align*}
   0  & = -\frac{1}{2 \kappa^{2}} \int_{ \partial D  }\Big\{  \big(  u^{\mathrm{ sc } }(\bm{ y } ,\bm{ d })N_{\bm{y}} u^{\mathrm{ sc } }(\bm{ y },-\hat{\bm{ x }} )
        + (\partial_{\bm{n}(\bm{y})} u^{\mathrm{ sc } }(\bm{ y } ,\bm{ d }) M_{\bm{y}}  u^{\mathrm{ sc } }(\bm{ y },-\hat{\bm{ x }} ) \\
      & \qquad\qquad\quad   - \big( (N_{\bm{y}} u^{\mathrm{ sc } }(\bm{ y } ,\bm{ d })  u^{\mathrm{ sc } }(\bm{ y },-\hat{\bm{ x }} )
        + (M_{\bm{y}} u^{\mathrm{ sc } }(\bm{ y } ,\bm{ d }) \partial_{\bm{n}(\bm{y})} u^{\mathrm{ sc } }(\bm{ y },-\hat{\bm{ x }} )
        \big)
                      \Big\} \,\,{\rm d}s(\bm{ y }).
  \end{align*}
  Using the above the integral equalities and the boundary conditions, we deduce that
  \begin{align*}
    &  u^{\infty}(\hat{\bm{ x }} ,\bm{ d }) -  u^{\infty}(-\bm{ d },-\hat{\bm{ x }}) \\
    = &  -\frac{1}{2 \kappa^{2}} \int_{ \partial D  }\Big\{  \big(  u(\cdot ,-\hat{\bm{ x }})N_{\cdot } u(\cdot ,\bm{ d })
                           + \partial_{\bm{n}(\cdot )}u(\cdot ,-\hat{\bm{ x }})  M_{\cdot }  u(\cdot ,\bm{ d })\big) \\
             & \qquad\qquad\quad   - \big( N_{\cdot }u(\cdot ,-\hat{\bm{ x }})   u(\cdot ,\bm{ d })
                    + M_{\cdot }u(\cdot ,-\hat{\bm{ x }})  \partial_{\bm{n}(\cdot )} u(\cdot ,\bm{ d }) \big)
                      \Big\} \,\,{\rm d}s(\cdot ) = 0.
  \end{align*}
  Hence the assertion follows.
\end{proof}

Define the \emph{far-field operator} $F\colon  L^2(\mathbb{S}) \to L^2(\mathbb{S})$ by
\begin{equation*}
	F g(\hat{\bm{ x }}) \coloneq \int_{ \mathbb{S}   } u^{\infty}(\hat{\bm{ x }}, \bm{ d }) g({\bm{ d }}) \,\,{\rm d}s(\bm{ d })
	\quad \hat{\bm{ x }} \in \mathbb{S}.
\end{equation*}

Now we are ready to obtain the relation between the propagation near-field operator $\mathcal{N}_{\mathrm{ pr } }$ and the far-field operator $F$.
\begin{theorem}\label{thm:far}
  We have the factorization
  \begin{equation*}
F = \mathcal{Q}\mathcal{N}_{\mathrm{ pr } } \mathcal{Q}^{\top} \mathcal{R},
  \end{equation*}
where $\mathcal{Q}^{\top}$ is the transpose operator of $\mathcal{Q}$ with respect to the bilinear $L^2$ dual product.
\end{theorem}
\begin{proof}
  Observe that the far-field pattern of $u^{\mathrm{ sc } }_{\mathrm{ pr } }$ coincides with $u^{\infty}$. The definition of $\mathcal{Q}$ and  the mixed reciprocity relation \emph{i.e.,} Lemma \ref{lem:reciprocity-mixed} imply
  \begin{equation*}
    ( \mathcal{Q} \mathcal{N}_{\mathrm{ pr } }h)(\hat{\bm{ x }} )
    = \int_{ S_R  } u^{\infty}(\hat{\bm{ x }} ,\bm{ y }) h(\bm{ y })\,\,{\rm d}s(\bm{ y }) = \int_{ S_R  } u^{\mathrm{ sc } }_{\mathrm{ pr } }(\bm{ y },-\hat{\bm{ x }}) h(\bm{ y })\,\,{\rm d}s(\bm{ y }),
  \end{equation*}
  for $h \in H^{-1/2}(S_\mathcal{R})$.
  Define $h=\mathcal{Q}^{\top}\mathcal{R}g$ for $g \in L^{2}(\mathbb{S} )$. Then the definitions of $\mathcal{Q}^{\top}$ and $\mathcal{Q}$ give
  \begin{align*}
    (\mathcal{Q} \mathcal{N}_{\mathrm{ pr } }\mathcal{Q}^{\top}\mathcal{R}g )(\hat{\bm{ x }} )
     = & \int_{ S_R  } u^{\mathrm{ sc } }_{\mathrm{ pr } }(\bm{ y },-\hat{\bm{ x }})( \mathcal{Q}^{\top}\mathcal{R}g)(\bm{ y })\,\,{\rm d}s(\bm{ y })  \\ 
     =  &   \int_{ \mathbb{S}  } \mathcal{Q} u^{\mathrm{ sc } }_{\mathrm{ pr } }(\cdot ,-\hat{\bm{ x }}) (\bm{ d })(\mathcal{R}g)(\bm{ d })\,\,{\rm d}s(\bm{ d })  
     =  \int_{ \mathbb{S}  }  u^{\infty}(\bm{ d },-\hat{\bm{ x }}) (\mathcal{R}g)(\bm{ d })\,\,{\rm d}s(\bm{ d }) \\
     = &  \int_{ \mathbb{S}  } \mathcal{R} u^{\infty}(\bm{ d },-\hat{\bm{ x }}) g(\bm{ d })\,\,{\rm d}s(\bm{ d }) 
        =   \int_{ \mathbb{S}  } u^{\infty}(-\bm{ d },-\hat{\bm{ x }}) g(\bm{ d })\,\,{\rm d}s(\bm{ d })\\
        =&  \int_{ \mathbb{S}  } u^{\infty}(\hat{\bm{ x }},\bm{ d }) g(\bm{ d })\,\,{\rm d}s(\bm{ d }) =(Fg) (\hat{\bm{ x }} ),
  \end{align*}
for $\hat{\bm{ x }}\in \mathbb{S}$,   where we used the reciprocity relation, \emph{i.e.,} Lemma \ref{lem:reciprocity-p-p}. Thus the proof is complete.
\end{proof}

\begin{remark}
  The factorization form from Theorem \ref{thm:far}  is already established for acoustic scattering, as well as for biharmonic scattering by obstacles subject to clamped or simply supported boundary conditions (see \cite{kirsch_factorization_2008,harris_factorization_2026,ozochiawaeze2026FactorizationMethodClamped}).
 We remark that  this approach requires that $\kappa^2$ is not a Dirichlet eigenvalue of $-\Delta$ in $D$ for acoustic scattering, and $\kappa^4$ is not a Dirichlet Dirichlet eigenvalue of $\Delta^2$ in $ D$ for biharmonic scattering. In contrast, the present proof can offer a simpler proof for these cases and avoid the assumption about the Dirichlet eigenvalue.
\end{remark}
\begin{theorem}\label{thm:reconstrucion-d-2}
  Assume that $\kappa$ is not a clamped transmission eigenvalue. Denote by $\phi^{(2)}_z(\hat{\bm{ x }})=e^{-\mathrm{ i } \kappa \hat{\bm{ x }} \cdot \bm{ z }}$ and  $(\lambda_{2,j},\psi_{2,j})_{j \in \mathbb{N}}$  the eigensystem of  $(\mathcal{Q}\mathcal{N}_{\mathrm{ pr }}\mathcal{Q}^{\top}\mathcal{R})_{\#}=|\mathrm{ Re }(\mathcal{Q}\mathcal{N}_{\mathrm{ pr }}\mathcal{Q}^{\top}\mathcal{R} )   | + |\mathrm{ Im }(\mathcal{Q}\mathcal{N}_{\mathrm{ pr }}\mathcal{Q}^{\top}\mathcal{R}) |$. Then  for $\bm{ z }\in  B_{R}$ we have

  \begin{equation*}
\bm{ z }\in  \overline{D} \iff\Big\{ \sum\limits_j \dfrac{|(\phi_z^{(2)} ,\psi_{2,j})_{L^2(\mathbb{S} )} |^2 }{| \lambda_{2,j} | }     \Big\}^{-1}>0.
  \end{equation*}
\end{theorem}
\begin{proof}
  This result follows directly from Theorem 3.11 in \cite{zhuFactorizationMonotonicityMethods2026} and Theorem \ref{thm:far}.
\end{proof}

\subsection{Neumann boundary condition}
In this subsection we extend the near-field factorization methods to the case of the Neumann boundary condition.

\subsubsection{Factorization method with the OtI operator}
First, we introduce the associated solution operator $G_{{\rm Neu}} \colon  H^{-3/2}(\partial D)\times H^{-1/2}(\partial D)\to L^{2}(S_R)$ by
$$G_{{\rm Neu}}
\begin{pmatrix}
  f_1\\ f_2
\end{pmatrix}
=v_{\mathrm{ pr } }|_{S_{R}} \quad \mathrm{ for } \ \begin{pmatrix}
  f_1\\ f_2
\end{pmatrix}\in  H^{-3/2}(\partial D)\times H^{-1/2}(\partial D),$$
where $v_{\mathrm{ pr } }=-(\Delta v -\kappa^2v)/(2 \kappa^{2})$ is the propagation component of $v$ and $v$ is the solution of the problem \eqref{eq:gbvp-1}-\eqref{eq:gbvp-3} with $(N v,M v)=(f_1,f_2)$.

The following lemma list some properties of the operator $G_{{\rm Neu}}$.
\begin{lemma}\label{lem:GN}
   \begin{itemize}
   \item[(1)] $G_{\mathrm{ Neu}}\colon H^{-3/2}(\partial D)\times H^{-1/2}(\partial D)\to L^2(S_R)$ is a linear and bounded operator.
   \item[(2)] $G_{\mathrm{ Neu}}\colon H^{-3/2}(\partial D)\times H^{-1/2}(\partial D)\to L^2(S_R)$ is compact and has dense range in $L^2(S_R)$.
     \item[(3)] The kernel of $G_{\mathrm{ Neu } }$ is given by $\mathrm{ Ker } (G_{\mathrm{Neu } })=\{(Nv,Mv)^{\top}|_{\partial D}\colon v \in H^{2}(D^{c})\\ \mathrm{satisfies}\ \Delta v -\kappa^2 v = 0 \ \mathrm{ in } \ D^{c}.  \}$.
   \end{itemize}
\end{lemma}
\begin{proof}
  (1) The proof is similar to that in (1) of Lemma \ref{lem:GD}. For brevity, we omit it.

  (2) The interior elliptic regularity immediately leads to the compactness of $G_{\mathrm{ Neu } }$. The Dirichlet-to-Neumann (DtN) operator $\Lambda\colon H^{3/2}(\partial D)\times H^{1/2}(\partial D)\to H^{-3/2}(\partial D)\times H^{-1/2}(\partial D)$ is defined as
  \begin{equation*}
\Lambda
\begin{pmatrix}
  f_{1}\\f_2
\end{pmatrix}
= \begin{pmatrix}
  N v\\ Mv
\end{pmatrix}|_{\partial D},
  \end{equation*}
  where $v$ solves the problem \eqref{eq:gbvp-1}-\eqref{eq:gbvp-3} with $(v,\partial_{\bm{n} } v)|_{\partial D}=(f_1,f_2)\in H^{3/2}(\partial D)\times H^{1/2}(\partial D)$. It follows from the well-posedness of the direct problem \eqref{eq:gbvp-1}-\eqref{eq:gbvp-3} under Dirichlet and Neumann boundary conditions that the DtN operator $\Lambda$ is an isomorphism from $ H^{3/2}(\partial D)\times H^{1/2}(\partial D)$ into $H^{-3/2}(\partial D)\times H^{-1/2}(\partial D)$. Let $v$ denote the solution of the problem \eqref{eq:gbvp-1}-\eqref{eq:gbvp-3} with $(Nv,Mv)^{\top}=(f_{1},f_{2})^{\top} \in  H^{-3/2}(\partial D)\times H^{-1/2}(\partial D)$. We observe that $v$ solves the problem \eqref{eq:gbvp-1}-\eqref{eq:gbvp-3} with $(v,\partial_{\bm{n} }  v)^{\top}=\Lambda^{-1}(f_{1},f_{2})^{\top}$. Therefore we have
  \begin{equation*}
G_{\mathrm{ Neu } }
\begin{pmatrix}
  f_1\\f_2
\end{pmatrix} =
G_{\mathrm{ Dir } }\Lambda^{-1}
\begin{pmatrix}
  f_1\\f_2
\end{pmatrix},
  \end{equation*}
  which yields $G_{\mathrm{ Neu } }=G_{\mathrm{ Dir } }\Lambda^{-1}$. From  (2) of Lemma \ref{lem:GD} and the isomorphism of $\Lambda^{-1}$, we prove the denseness of $G_{\mathrm{ Neu } }$ in $L^2(S_{R})$.

  (3) Take any $(f_1,f_2)^{\top} \in \mathrm{ Ker } (G_{\mathrm{ Neu } })$. There exists $v \in H^{2}_{\mathrm{ loc } }(D^c)$ solving the  Neumann problem \eqref{eq:gbvp-1}-\eqref{eq:gbvp-3}  with  $(N v,M v)|_{\partial D}=(f_1,f_2)$ such that $v_{\mathrm{ pr } }=0$ on $S_R$, where $v_{\mathrm{ pr } }$ is the propagation part of $v$. Note that $v_{\mathrm{ pr } }$ satisfies the Helmholtz equation in $D^{c}$ and the Sommerfeld radiation condition and thus the uniqueness of the exterior Helmholtz boundary value problem gives $v_{\mathrm{ pr } }=0$ in $\mathbb{R}^{2}\setminus \overline{B_{R}}$. Using the unique continuation principle, we see that $v_{\mathrm{ pr } }=0$ and $v=v_{\mathrm{ ev } }$  in $D^{c}$, where $v_{\mathrm{ ev } }=(\Delta v + \kappa^2 v)/(2 \kappa^{2})$ represents the evanescent component of $v$. Thus  $(f_1,f_2)^{\top}=(N v,M v )^{\top}|_{\partial D} \in  \{(N v,Mv)^{\top}\colon  v \in H^{2}(D^{c})\ \mathrm{satisfies}\ \Delta v -\kappa^2 v = 0 \ \mathrm{ in } \ D^{c}. \}$.

Take any $(f_1,f_2)^{\top}\in  \{(N v,Mv)^{\top}\colon  v \in H^{2}(D^{c})\ \mathrm{satisfies}\ \Delta v -\kappa^2 v = 0 \ \mathrm{ in } \ D^{c}. \}$. By definition, $(f_1,f_2)=(Nv, Mv)$  for some $v \in H^{2}(D^c)$ solving the modified Helmholtz equation. Since $v$ is also the solution of the problem \eqref{eq:gbvp-1}-\eqref{eq:gbvp-3} with $(Nv,Mv )|_{\partial D}=(f_1,f_2)$, $v_{\mathrm{ pr } }=0$ in $D^c$ implies $(f_1,f_2)\in \mathrm{ Ker } (G_{\mathrm{ Neu } })$, which proves the desired conclusion.
 \end{proof}

The range of the operator $G_{\mathrm{Neu} }$ could characterize the obstacle as follows.
\begin{theorem}\label{thm:ran-GN}
 For $\bm{ z }\in  B_R$,  $\Phi_{\kappa}(\cdot ,\bm{ z })|_{S_R} \in \mathrm{ Ran } (G_{\mathrm{ Neu } })$ if and only if $\bm{ z }\in \overline{D}$.
\end{theorem}
 \begin{proof}
   We first assume $\bm{ z }\in \overline{D}$. $\Phi_{\kappa}(\cdot ,\bm{ z })|_{S_R}\in \mathrm{ Ran } (G_{\mathrm{ Neu } })$ follows from that  $\mathbb{G}(\cdot ,\bm{ z })$ is the solution of the problem \eqref{eq:gbvp-1}-\eqref{eq:gbvp-3} with  the boundary data $(N_{\cdot }\mathbb{G}(\cdot ,\bm{ z }), M_{\cdot } \mathbb{G}(\cdot ,\bm{ z }) )$ and $\Phi_{\kappa}(\cdot ,\bm{ z })|_{S_R} = -2 \kappa^2 \mathbb{G}_{\mathrm{ pr } }(\cdot ,\bm{ z })|_{S_{R}}$.

   Next we consider $\bm{ z }\in D^c$. Suppose that there exists $(f_1,f_2 )^{\top} \in  H^{-3/2}(\partial D)\times H^{-1/2}(\partial D)$ such that   $\Phi_{\kappa}(\cdot ,\bm{ z })|_{S_R} = G_{\mathrm{ Neu } }.(f_1,f_2 )^{\top}$.   This means $v_{\mathrm{ pr } }=\Phi_{\kappa}(\cdot ,\bm{ z })$ on $S_R$,  where $v_{\mathrm{ pr } }$ is the propagation component of $v$ and $v \in H^{2}_{\mathrm{ loc } }(D^c)$ is the solution of the problem with $(Nv,M v)=(f_1,f_2)$. By the uniqueness of the exterior  Helmholtz boundary value problem and the unique continuation principle, we see that  $v_{\mathrm{ pr } }= \Phi_{\kappa}(\cdot ,\bm{ z })$ in $\mathbb{R}^{2}\setminus (\overline{D}\cup {\bm z})$, which is a contradiction in view of the facts that $v_{\mathrm{ pr } }$ is smooth while $\Phi_{\kappa}(\cdot ,\bm{ z })$ has a singularity at $\bm{ x }=\bm{ z }$.
\end{proof}

Define the operator $\mathcal{S}_{{\rm Neu}}\colon H^{3/2}(\partial D)\times H^{1/2}(\partial D)\to H^{-3/2}(\partial D)\times H^{-1/2}(\partial D)$ by 
\begin{equation}
	\label{eq:op-s-n}
	\displaystyle
	\mathcal{S}_{{\rm Neu}}
	\begin{pmatrix} 
		\tau \\ \sigma 
	\end{pmatrix} ({\bm x})
	\coloneqq \begin{pmatrix}    \displaystyle
		N_{\bm x} \int_{ \partial D  } \Big( N_{\bm y} \mathbb{G}(\bm{ x },\bm{ y }) \tau(\bm{ y }) +  M_{\bm y}\mathbb{G}(\bm{ x },\bm{ y })\sigma(\bm{ y })\Big) \,\,{\rm d}  s(\bm{ y }) \\[5mm]
		\displaystyle
		M_{\bm x} \int_{ \partial D  } \Big( N_{\bm y} \mathbb{G}(\bm{ x },\bm{ y }) \tau(\bm{ y }) +  M_{\bm y}\mathbb{G}(\bm{ x },\bm{ y })\sigma(\bm{ y })\Big) \,\,{\rm d} s(\bm{ y })
	\end{pmatrix},
      \end{equation}
for $(\tau,\sigma)^{\top}\in H^{3/2}(\partial D)\times H^{1/2}(\partial D)$ and $\bm{ x }\in \partial D$.
      
\begin{theorem}\label{thm:TN-N}
  It holds that
  \begin{equation*}
\mathcal{T} \mathcal{N}_{\mathrm{ pr } } =2 \kappa^2\mathcal{ G}_{\mathrm{ Neu} }\mathcal{S}_{\mathrm{ Neu } }^{*} \mathcal{ G}_{\mathrm{ Neu } }^{*},
  \end{equation*}
where $\mathcal{T}$, $\mathcal{N}_{\mathrm{ pr } }$, $\mathcal{S}_{\mathrm{ Neu } }$ and $G_{\mathrm{ Neu } }$ are defined above, and $\mathcal{ G}_{\mathrm{ Neu } }=\mathcal{T}G_{\mathrm{ Neu } }$.
\end{theorem}
\begin{proof}
  The incident operator $H_{\mathrm{ Neu } }\colon L^2(S_R)\to  H^{-3/2}(\partial D)\times H^{-1/2}(\partial D)$ is defined as
  \begin{equation*}
    (H_{\mathrm{ Neu } }g)(\bm{ x }) =
    \begin{pmatrix}     \displaystyle
     N_{\bm{ x }} \int_{S_R} \Phi_{\kappa}(\bm{ x },\bm{ y }) g(\bm{ y }) \,\,{\rm d}s(\bm{ y })\\
      \displaystyle
      M_{\bm{ x }} \int_{S_{R}} \Phi_{\kappa}(\bm{ x },\bm{ y }) g(\bm{ y }) \,\,{\rm d}s(\bm{ y })
    \end{pmatrix} \quad \mathrm{ for } \ g \in L^{2}(S_{R}), \ \bm{ x }\in \partial D.
  \end{equation*}
and the adjoint of $H_{\mathrm{ Dir } }$ with respect tot the sesquilinear dual product is given by
  \begin{equation*}
    H_{\mathrm{ Neu } }^{*}
    \begin{pmatrix}
      \tau \\ \sigma
    \end{pmatrix}(\bm{ x })
    = \int_{ \partial D  }\big\{N_{\bm{ y }} \overline{\Phi_{\kappa}(\bm{ x } ,\bm{ y })}\tau(\bm{ y })+ M_{\bm{ y }}\overline{\Phi_{\kappa}(\bm{ x } ,\bm{ y })} \sigma(\bm{ y }) \big\} \,\,{\rm d}s(\bm{ y }) 
  \end{equation*}
  for   $ (\tau, \sigma)^{\top} \in  H^{3/2}(\partial D)\times H^{1/2}(\partial D)$ and  $\bm{ x }\in  S_{R}$. 
Besides, the transpose operator $H_{\mathrm{ Neu} }^{\top}\colon H^{3/2}(\partial D)\times H^{1/2}(\partial D)\to L^2(S_{R})$ is represented as 
    \begin{equation*}
    H_{\mathrm{Neu } }^{\top}
    \begin{pmatrix}
      \tau \\ \sigma
    \end{pmatrix}(\bm{ x })
    = \int_{ \partial D  }\big\{ N_{\bm{ y }}\Phi_{\kappa}(\bm{ x } ,\bm{ y })\tau(\bm{ y })+ M_{\bm{ y }} \Phi_{\kappa}(\bm{ x } ,\bm{ y })  \sigma(\bm{ y }) \big\} \,\,{\rm d}s(\bm{ y }) 
  \end{equation*}
  for   $ (\tau, \sigma)^{\top} \in  H^{3/2}(\partial D)\times H^{1/2}(\partial D)$ and  $\bm{ x }\in  S_{R}$.
  Lemma \ref{lem:op-T} shows
  \begin{equation}\label{eq:H-a-t}
  H_{\mathrm{ Neu } }^{*}= \mathcal{T} H_{\mathrm{Neu} }^{\top}.
  \end{equation}
Notice that $ H_{\mathrm{Neu } }^{\top} (\tau,\sigma)^{\top}=v_{\mathrm{ pr } }$, where $v_{\mathrm{ pr } }$ is the propagation component of $v$ and $v$ takes the following form
    \begin{equation*}
 v(\bm{ x })
 =-2 \kappa^2 \int_{ \partial D  }\big\{N_{\bm{ y }}\mathbb{G}(\bm{ x } ,\bm{ y })\tau(\bm{ y })
 + M_{\bm{ y }} \mathbb{G}(\bm{ x } ,\bm{ y }) \sigma(\bm{ y }) \big\} \,\,{\rm d}s(\bm{ y }) \quad \mathrm{ for }  \ \bm{ x }\in  D^{c}. 
\end{equation*}
Moreover, $v$ satisfies \eqref{eq:gbvp-1}-\eqref{eq:gbvp-3} with the boundary $(Nv,Mv)^{\top}=-2 \kappa^2\mathcal{S}_{\mathrm{ Neu } }(\tau,\sigma)^{\top}$. Then
\begin{equation}\label{eq:H-transpose}
  H_{\mathrm{ Neu } }^{\top}= G_{\mathrm{ Neu } }.\mathcal{S}_{\mathrm{ Neu } }.
\end{equation}
It is easy to see that $\mathcal{N}_{\mathrm{ pr } }g$ corresponds to the propagation component of the solution of the problem \eqref{eq:gbvp-1}-\eqref{eq:gbvp-3} with boundary data $-H_{\mathrm{ Neu } } g$, which yields
\begin{equation}
  \label{eq:N-pr-N}
\mathcal{N}_{\mathrm{ pr } } =- G_{\mathrm{ Neu } } H_{\mathrm{ Neu } }.
\end{equation}
Therefore, \eqref{eq:H-a-t}, \eqref{eq:H-transpose} and \eqref{eq:N-pr-N} result in the conclusion of the theorem.
\end{proof}

By virtue of Lemmas  \ref{lem:op-T} and \ref{lem:GN}, and Theorem \ref{thm:ran-GN},  we now state the properties of the operator $\mathcal{G}_{\mathrm{ Neu } }$. To avoid the repetition, we omit the proof.
\begin{theorem}\label{thm:GN}
  \begin{itemize}
  \item[(1)] The operator  $\mathcal{G}_{\mathrm{ Neu } }$ is compact and has dense range.

    \item[(2)] For $\bm{ z }\in  B_R$,  $\overline{\Phi_{\kappa}(\cdot ,\bm{ z })}|_{S_R} \in \mathrm{ Ran } (\mathcal{G}_{\mathrm{ Neu } })$ if and only if $\bm{ z }\in \overline{D}$.
  \end{itemize}
\end{theorem}

The wavenumber $\kappa$ is said to be a free transmission eigenvalue,  if the following eigenvalue problem admits nontrivial solution
\begin{equation*}
	\begin{aligned}
		\Delta v - \kappa^2 v & = 0   \quad \mathrm{ in } ~ D^{\rm c}, \\
		\Delta w + \kappa^2 w& = 0   \quad \mathrm{ in } ~ D, \\
		(M(v+w), N( v + w))  & = \bm{0}  \quad \mathrm{ on } ~ \partial D, 
	\end{aligned}
\end{equation*}
where $v$ decays exponentially as the argument tends to infinity.

The operator $\tilde{\mathcal{S}}_{\mathrm{ Neu } }$ can be defined similarly based on \eqref{eq:op-s-n} if $\mathbb{G}$ is replaced by $\widetilde{\mathbb{G}}$. The potential theory implies that  $\tilde{\mathcal{S}}_{\mathrm{Neu } }$ is a linear and bounded operator from $ H^{3/2}(\partial D)\times H^{1/2}(\partial D)$ into $H^{-3/2}(\partial D)\times H^{-1/2}(\partial D)$. Using Theorem 3.14 in \cite{zhuFactorizationMonotonicityMethods2026}, we can summarize the following properties of $\mathcal{S}_{\mathrm{ Neu } }$.
      \begin{theorem}\label{thm:middle-n}
	\begin{enumerate}
		\item[(a)] The operator $\mathcal{S}_{{\rm Neu}}$ is an isomorphism if $\kappa$ is not a fourth root of a Neumann eigenvalue of the bi-Laplacian operator $\Delta^2$ in $D$.
		\item[(b)]  $\mathrm{Im}\, \left\langle
		\mathcal{S}_{{\rm Neu}}\begin{pmatrix} \tau\\ \sigma\end{pmatrix},
		\begin{pmatrix} \tau\\ \sigma \end{pmatrix}
		\right\rangle <0$  for all   $\begin{pmatrix} \tau\\ \sigma\end{pmatrix} \in \overline{{\rm Ran}(\mathcal{G}_{{\rm Neu}}^{*})}$ with $\begin{pmatrix} \tau\\ \sigma \end{pmatrix}\not= \bm{ 0 }$ if $\kappa$ is not a free transmission eigenvalue.
		
		\item[(c)] $\tilde{\mathcal{S}}_{{\rm Neu}}$ is self-adjoint and  positive coercive.
		
		\item[(d)]  $\mathcal{S}_{{\rm Neu}} - \tilde{\mathcal{S}}_{{\rm Neu}}$ is compact.
	\end{enumerate}
      \end{theorem}

      We have the following theorem, which provides the imaging function of finding the Neumann obstacle.
      \begin{theorem}\label{thm:reconstrucion-n-1}
          Assume that $\kappa$ is not a free transmission eigenvalue. Denote by Let  $\phi^{(1)}_{\bm{ z }}(\cdot )=\overline{\Phi_{\kappa}(\cdot ,\bm{ z })}$ and $(\lambda_{1,j},\psi_{1,j})_{j \in \mathbb{N}}$  the eigensystem of $(\mathcal{T}\mathcal{N}_{\mathrm{ pr } })_{\#}=|\mathrm{ Re }(\mathcal{T}\mathcal{N}_{\mathrm{ pr } } )   | + |\mathrm{ Im }(\mathcal{T}\mathcal{N}_{\mathrm{ pr } }) |$. Then  for $\bm{ z }\in  B_{R}$ we have

  \begin{equation*}
\bm{ z }\in  \overline{D} \iff\Big\{ \sum\limits_j \dfrac{|( \phi^{(1)}_{\bm{ z }},\psi_{1,j})_{L^2(S_{R} )} |^2 }{| \lambda_{1,j} | }     \Big\}^{-1}>0,
  \end{equation*}

      \end{theorem}
      \begin{proof}
        By Theorem \ref{thm:TN-N}, \ref{thm:GN} and \ref{thm:middle-n}, we conclude that the ranges of $(\mathcal{T}\mathcal{N}_{\mathrm{ pr } })_{\#}^{1/2}$ and $\mathcal{G}_{\mathrm{ Neu } }$ coincide. It follows from Theorem \ref{thm:GN}  and Picard's theorem that the proof is finished.
      \end{proof}

\subsubsection{Factorization method with the data-to-pattern operator}
We investigate a factorization method based on the data-to-pattern operator operator for the case of the Neumann boundary condition.

Applying Theorems \ref{lem:reciprocity-mixed} and \ref{lem:reciprocity-p-p} and following the argument in Theorem \ref{thm:far} can give rise to the following conclusion.
\begin{theorem}\label{thm:far-n}
  We have the factorization
  \begin{equation*}
F = \mathcal{Q}\mathcal{N}_{\mathrm{ pr } } \mathcal{Q}^{\top} \mathcal{R}.
  \end{equation*}
\end{theorem}
\begin{theorem}\label{thm:reconstrucion-n-2}
  Assume that $\kappa$ is not a free transmission eigenvalue. Denote by $\phi^{(2)}_{\bm{ z }} (\hat{\bm{ x }})= e^{-\mathrm{ i } \kappa \hat{\bm{ x }} \cdot \bm{ z }} $ and $(\lambda_{2,j},\psi_{2,j})_{j \in \mathbb{N}}$  the eigensystem of  the operator $(\mathcal{Q}\mathcal{N}_{\mathrm{ pr }}\mathcal{Q}^{\top}\mathcal{R})_{\#}=|\mathrm{ Re }(\mathcal{Q}\mathcal{N}_{\mathrm{ pr }}\mathcal{Q}^{\top}\mathcal{R} )   | + |\mathrm{ Im }(\mathcal{Q}\mathcal{N}_{\mathrm{ pr }}\mathcal{Q}^{\top}\mathcal{R}) |$. Then  for $\bm{ z }\in  B_{R}$ we have
  \begin{equation*}
\bm{ z }\in  \overline{D} \iff\Big\{ \sum\limits_j \dfrac{|(\phi^{(2)}_{\bm{ z }},\psi_{2,j})_{L^2(\mathbb{S} )} |^2 }{| \lambda_{2,j} | }     \Big\}^{-1}>0.
  \end{equation*}

\end{theorem}
\begin{proof}
   This follows immediately from Theorem 3.17 in \cite{zhuFactorizationMonotonicityMethods2026} and Theorem \ref{thm:far-n}.
\end{proof}

\section{The approximation factorization methods}
This section is devoted to the approximate factorization methods, which are based on the asymptotic relation the near-field operator $\mathcal{N}$ and the propagation near-field operator $\mathcal{N}_{\mathrm{ pr } }$ for sufficiently $R$. To this end, we first analyze the asymptotic behavior of the evanescent component.

\begin{lemma}\label{lem:estimate-ev}
  When $R$ is large enough, we have
  \begin{equation*}
| u^{\mathrm{ sc }} _{\mathrm{ ev } }(\bm{ x },\bm{ y }) | \leq C \dfrac{e^{-\kappa R}}{\kappa^3R}\quad \mathrm{ for } \ \bm{ x },\bm{ y }\in S_{R},
\end{equation*}
where the constant $C>0$ does not depend on $R$, yet it may depend on $\kappa$ and $D$. 
\end{lemma}
\begin{proof}
  Let us focus on the Dirichlet boundary condition. The proof is similar for the Neumann boundary condition.
  From the representation of the scattered field (see Lemma 2.2 in \cite{zhu_direct_2025}), it follows that
  \begin{align*}
     u^{\mathrm{ sc }} _{\mathrm{ ev } }(\bm{ x },\bm{ y })  =&
               \frac{1}{2 \kappa^{2}} \int_{\Gamma}\Big\{
                  \big( \Phi_{\mathrm{ i } \kappa}(\bm{x},\cdot )N_{\cdot }  u^{\mathrm{ sc }}(\cdot ,\bm{ y })
                  + \partial_{\bm{n}(\cdot) } \Phi_{\mathrm{ i } \kappa}(\bm{x},\cdot ) M_{\cdot }  u^{\mathrm{ sc }}(\cdot ,\bm{ y }) \big)\\
              &\qquad\quad  - \big( (N_{\cdot }  \Phi_{\mathrm{ i } \kappa}(\bm{x},\cdot ) )   u^{\mathrm{ sc }}(\cdot ,\bm{ y })
                    + (M_{\cdot }  \Phi_{\mathrm{ i } \kappa}(\bm{x},\cdot ))  \partial_{\bm{n}(\cdot )}  u^{\mathrm{ sc } }(\cdot ,\bm{ y })  \big)
                \Big\} \;\mathrm{d}s(\cdot ),
  \end{align*}
  for $\bm{ x }$, $\bm{ y }\in S_{R}$. Using the Bessel recurrences formula (see eq. 10.6.2 in \cite{olverNISTHandbookMathematical2010}), we obtain
\begin{align*}
  \frac{\mathrm{ d } }{\mathrm{ d }t } H^{{(1)}}_{0}(t) &= - H^{{(1)}}_{1}(t) , \quad   \frac{\mathrm{ d }^{2} }{\mathrm{ d }t^{2} } H^{{(1)}}_{0}(t) = - H^{{(1)}}_{0}(t) + \frac{1}{t} H^{{(1)}}_{1}(t),
\quad \mathrm{ for } \ t>0.
\end{align*}
Besides, the estimates for the Hankel functions are as follows (see \cite[(1.22)-(1.23)]{chandler-wildeConditionNumberEstimates2009}).
\begin{equation*}
  | H^{{(1)}}_{0}(t)  | \leq \sqrt{ \frac{2}{\pi t} }, \quad
  | H^{{(1)}}_{1}(t) | \leq  \sqrt{ \frac{2}{\pi t} } + \frac{2}{\pi t}
  \quad \mathrm{ for } \ t>0.
\end{equation*}
  Recall that there exists a constant $C>0$ such that
  \begin{equation*}
    \|\phi\|_{H^{3/2}(\partial D)} + \|\partial_{\bm{n} } \phi\|_{H^{1/2}(\partial D)}
    \leq C \| \phi \|_{W^{2,\infty}(D)},
  \end{equation*}
  for all $\phi \in C^{2}(\overline{D})$. Then we obtain
  \begin{align*}
    \|\Phi_{\kappa}(\cdot ,\bm{ y })\|_{H^{3/2}(\partial D)} + \|\partial_{\bm{n}(\cdot ) } \Phi_{\kappa}(\cdot ,\bm{ y })\|_{H^{1/2}(\partial D)} 
    &\leq C \| \Phi_{\kappa}(\cdot ,\bm{ y }) \|_{W^{2,\infty}( D)} \\
    &\leq C (\kappa R)^{-\frac{1}{2}}
  \end{align*}
  for  $y \in S_R$. This combined with the fact that $ u^{\mathrm{ sc }}(\cdot ,\bm{ y })$ satisfies the Dirichlet boundary condition, implies
  \begin{equation}
    \label{eq:estimate-usc}
 \| u^{\mathrm{ sc }}(\cdot ,\bm{ y })\|_{H^{3/2}(\partial D)} + \|\partial_{\bm{n}(\cdot ) }  u^{\mathrm{ sc }}(\cdot ,\bm{ y })\|_{H^{1/2}(\partial D)} \leq C (\kappa R)^{-\frac{1}{2}}. 
  \end{equation}
  Using the well-posedness of the problem \eqref{eq:gbvp-1}-\eqref{eq:gbvp-3}
  \begin{align}
    \notag
    \| M_{\cdot } u^{\mathrm{ sc }}(\cdot ,\bm{ y })&\|_{H^{-1/2}(\partial D)} + \|N_{\cdot } u^{\mathrm{ sc }}(\cdot ,\bm{ y })\|_{H^{-3/2}(\partial D)}\\
    \label{eq:estimate-u-m-n}
    &\leq C \| u^{\mathrm{ sc }}(\cdot ,\bm{ y })\|_{H^{3/2}(\partial D)} + \|\partial_{\bm{n}(\cdot ) }  u^{\mathrm{ sc }}(\cdot ,\bm{ y })\|_{H^{1/2}(\partial D)} \leq C (\kappa R)^{-\frac{1}{2}}. 
  \end{align}
From the recurrence relations (see eqs. 10.29.2 and 10.29.3 in \cite{olverNISTHandbookMathematical2010}),  the derivatives of $K_{0}$ are given by
  \begin{align*}
    \frac{\mathrm{ d } }{\mathrm{ d }t } K_{0}(t) &= - K_{1}(t) , \quad
    \frac{\mathrm{ d }^{2} }{\mathrm{ d }t^{2} } K_{0}(t) = K_{0}(t) + \frac{1}{t}K_{1}(t),\\
    \frac{\mathrm{ d }^{3} }{\mathrm{ d }t^{3} } K_{0}(t) &=  -(1+\frac{2}{t^{2}} )K_{1}(t) - \frac{1 }{t}K_{0}(t)
\quad \mathrm{ for } \ t>0.
  \end{align*}
    Recall that there exists a constant $C>0$ such that
  \begin{equation*}
    \|\phi\|_{H^{3/2}(\partial D)} + \|\partial_{\bm{n} } \phi\|_{H^{1/2}(\partial D)} 
    + \|M\phi\|_{H^{-1/2}(\partial D)} + \|N\phi\|_{H^{-3/2}(\partial D)}
    \leq C \| \phi \|_{W^{3,\infty}(D)},
  \end{equation*}
  for all $\phi \in C^{3}(\overline{D})$.
  In view of the asymptotic behaviors $K_n(t)\sim\sqrt{\frac{\pi}{2t}}e^{-t}$ as $t\to +\infty$ (see eq. 10.25.3 in \cite{olverNISTHandbookMathematical2010}), we have
  \begin{align}
    \notag
    \| \Phi_{\mathrm{ i }\kappa }(\bm{ x },&\cdot )\|_{H^{3/2}(\partial D)}
    + \|\partial_{\bm{n}(\cdot ) }  \Phi_{\mathrm{ i }\kappa }(\bm{ x },\cdot )\|_{H^{1/2}(\partial D)}\\
    \label{eq:estimate-k-m-n}
    &+  \|M_{\cdot } \Phi_{\mathrm{ i }\kappa }(\bm{ x },\cdot )\|_{H^{-1/2}(\partial D)}
    + \|N_{\cdot }\Phi_{\mathrm{ i }\kappa }(\bm{ x },\cdot )\|_{H^{-3/2}(\partial D)}
    \leq C  \dfrac{e^{-\kappa R}}{ \sqrt{ \kappa R }},
  \end{align}
  where $R$ is large enough.
  The conclusion follows from \eqref{eq:estimate-usc}, \eqref{eq:estimate-u-m-n} and \eqref{eq:estimate-k-m-n}.
\end{proof}

With Lemma \ref{lem:estimate-ev}, we arrive at the following theorem.
\begin{theorem}\label{thm:N-Npr}
  When $R$ is large enough, we have
  \begin{equation*}
    \| \mathcal{N}-\mathcal{N}_{\mathrm{ pr } } \|_{L^2(S_R)\to L^2(S_R)} \leq C \kappa^{-3} e^{-\kappa R},
  \end{equation*}
  where the constant $C>0$ is independent of $R$. 
\end{theorem}
\begin{proof}
  Let $g \in L^{2}(S_R)$. The Cauchy-Schwartz inequality and Lemma \ref{lem:estimate-ev} yield
  \begin{align*}
    \| \mathcal{N}g-\mathcal{N}_{\mathrm{ pr } }g \|_{L^2(S_R)}^{2}
    &\leq \int_{ S_{R} \times S_R } | u^{\mathrm{ sc } }_{\mathrm{ ev } }(\bm{ x },\bm{ y }) | ^2 \,\,{\rm d}s(\bm{ x }) {\rm d}s(\bm{ y }) \| g \|_{L^2(S_R)}^2\\
    &\leq C \kappa^{-6} e^{-2 \kappa R} \| g \|_{L^2(S_R)}^2.
  \end{align*}
Thus the proof is now complete.
\end{proof}

The following lemma states the estimate for the norm of the operator $\mathcal{T}$.
\begin{lemma}\label{lem:estimate-T}
  $\| \mathcal{T} \|_{L^2(S_R)\to L^2(S_R)}=1.$
\end{lemma}
\begin{proof}
  The estimate is a direct consequence of the fact that $|\frac{\overline{ H^{{(1)}}_{n}(t) }}{ H^{{(1)}}_{n}(t)}  |=1 $ for $t>0$.
\end{proof}

In view of Lemma \ref{lem:estimate-T} and Theorem \ref{thm:N-Npr}, we establish the following theorem.
\begin{theorem}\label{thm:TN-TNpr}
  When $R$ is large enough, we have
  \begin{equation*}
    \| \mathcal{T}\mathcal{N}-\mathcal{T}\mathcal{N}_{\mathrm{ pr } } \|_{L^2(S_R)\to L^2(S_R)} \leq C \kappa^{-3} e^{-\kappa R},
  \end{equation*}
  where the constant $C>0$ is independent of $R$. 
\end{theorem}

The integral property of periodic functions gives rise to the estimate of $\| \mathcal{R} \|$.
\begin{lemma}\label{lem:estimate-R}
$
\| \mathcal{R} \|_{L^2(\mathbb{S} )\to L^2(\mathbb{S} )}=1.
$
\end{lemma}

In the sequel, we esimate the norm of the operator $\mathcal{Q}$.
\begin{lemma}\label{lem:estimate-Q}
  When $R$ is large enough, we have
  \begin{equation*}
\| \mathcal{Q} \|_{{L^2(S_R)\to L^2(\mathbb{S} )}} \leq C \sqrt{ \kappa },
  \end{equation*}
  where the constant $C>0$ is independent of $R$ and $\kappa$. 
\end{lemma}
\begin{proof}
  We start by proving that for $t\geq 1$ there holds
  \begin{equation}\label{eq:estimate-abs-phi}
|H^{{(1)}}_n(t)| \geq \frac{C}{\sqrt{ t }} \quad \forall n \in \mathbb{Z},
  \end{equation}
  where $C= | H^{{(1)}}_{0}(1) | $. For $t>0$ and $n \in \mathbb{Z}$, $H^{{(1)}}_{-n}(t)=(-1)^nH^{(1)}_n(t)$. Then it suffices to consider $n\geq 0$.  The integral representation of $|H^{(1)}_n  |^2$ (see eq. 10.9.30 in \cite{olverNISTHandbookMathematical2010}) is given by
  \begin{equation*}
    |H^{{(1)}}_n(t)|^{2 }= J_n(t)^2 + Y_{n}(t)^2
    = \frac{8}{\pi} \int_{ 0  } ^{+\infty} K_0(2 t\sinh u)\cosh (2nu) \,\,{\rm d}u \quad t>0.
  \end{equation*}
  Since $\cosh(2nu)\geq 1$ for $u\geq0$ and $n\geq 0$,
    \begin{equation*}
    |H^{{(1)}}_n(t)|^{2 }
    \geq \frac{8}{\pi} \int_{ 0  } ^{+\infty} K_0(2 t\sinh u) \,\,{\rm d}u
    = | H^{(1)}_0(t) |^{2}. 
  \end{equation*}
  Inserting $y=2t \sinh u$ into the integral gives
  \begin{equation*}
    | H^{(1)}_0(t) |^{2}
    = \frac{4}{\pi^{2}t} \int_{ 0  } ^{+\infty} \frac{K_0(y)}{\sqrt{ 1+\frac{y^{2}}{4 t^{2}} }} \,\,{\rm d}y,
  \end{equation*}
  which is equivalent to
  \begin{equation*}
 t| H^{(1)}_0(t) |^{2}
    = \frac{4}{\pi^{2}} \int_{ 0  } ^{+\infty} \frac{K_0(y)}{\sqrt{ 1+\frac{y^{2}}{4 t^{2}} }} \,\,{\rm d}y,
  \end{equation*}
  Notice that $\sqrt{ 1+ \frac{y^{2}}{4t^{2}} }$ is decreasing for $t>0$ when $y$ is fixed and $K_0(y)>0$. Then $ t| H^{(1)}_0(t) |^{2}$ is increasing for $t>0$. Therefore,
$ t| H^{(1)}_0(t) |^{2}\geq  | H^{(1)}_0(1) |^{2}$,
  which yields \eqref{eq:estimate-abs-phi}.

  Let $\varphi \in  L^{2}(S_R)$ and $\varphi = \sum_{n \in \mathbb{Z}} \varphi_n \frac{e^{\mathrm{ i } n\theta}}{\sqrt{ 2\pi R }}$. Then using the inequality \eqref{eq:estimate-abs-phi}
  \begin{align*}
    \| \mathcal{Q}\varphi \|_{L^2(\mathbb{S} )}^2
    & =  \| 4 \sum_{n \in \mathbb{Z}}\frac{(-\mathrm{ i } )^{n+1}}{H^{(1)}_n(\kappa R)}  \frac{ \varphi_n}{\sqrt{ 2\pi R }}e^{\mathrm{ i } n\theta} \|_{L^2(\mathbb{S} )}^2
                                  = \frac{8}{\pi} \sum_{n \in \mathbb{Z}} \frac{1}{R | H^{(1)}_{n}(\kappa R) |^{2} }| \varphi_{n} |^{2}\\
    & \leq C \kappa   \| \varphi \|_{L^2(S_R)}^{2} .
  \end{align*}
  This concludes the proof.
\end{proof}

We are now ready to estimate the norm of the difference $\mathcal{Q}\mathcal{N}\mathcal{Q}^{\top}\mathcal{R}-\mathcal{Q}\mathcal{N}_{\mathrm{ pr } }\mathcal{Q}^{\top}\mathcal{R}$ in the following theorem.
\begin{theorem}\label{thm:QN-QNpr}
  When $R$ is large enough, there holds
  \begin{equation*}
    \| \mathcal{Q}\mathcal{N}\mathcal{Q}^{\top}\mathcal{R}-\mathcal{Q}\mathcal{N}_{\mathrm{ pr } }\mathcal{Q}^{\top} \|_{L^{\mathbb{S} }\to L^2(\mathbb{S} )}
    \leq C \kappa^{-2} e^{-\kappa R},
  \end{equation*}
where $C$ is a constant independent of $R$, but it may depend on $\kappa$ and $D$.
\end{theorem}
\begin{proof}
  The assertion is obtained directly from Lemmas \ref{lem:estimate-R}-\ref{lem:estimate-Q} and Theorem \ref{thm:N-Npr}.
\end{proof}
\begin{remark}
  From Theorems \ref{thm:TN-TNpr} and \ref{thm:QN-QNpr} and the inequality on page 30 of \cite{leichleiter2021factorziation}, we deduce that for $\alpha \in (\frac{1}{2},1)$ and sufficiently large $R$ , the following estimate holds
  \begin{align*}
    \| (\mathcal{T}\mathcal{N})_{\#} -  (\mathcal{T}\mathcal{N}_{\mathrm{ pr } })_{\#}\|_{L^2(S_R)\to L^2(S_{R})}
    \leq &C_{\alpha}^{(1)} \| \mathcal{T}\mathcal{N} -  \mathcal{T}\mathcal{N}_{\mathrm{ pr } }\|_{L^2(S_R)\to L^2(S_{R})}^{\alpha}\\
    \leq& C_{\alpha}^{(2)} \kappa^{-3\alpha} e^{-\alpha \kappa R},
  \end{align*}
  and
    \begin{align*}
    \| (\mathcal{Q}\mathcal{N}\mathcal{Q}^{\top}\mathcal{R})_{\#} -  (\mathcal{Q}\mathcal{N}_{\mathrm{ pr } }\mathcal{Q}^{\top}\mathcal{R})_{\#}\|_{L^2(\mathbb{S} )\to L^2(\mathbb{S} )}
    \leq &C_{\alpha}^{(3)} \| \mathcal{Q}(\mathcal{N} -  \mathcal{N}_{\mathrm{ pr } })\mathcal{Q}^{\top}\mathcal{R}\|_{L^2(\mathbb{S} )\to L^2(\mathbb{S} )}^{\alpha}\\
    \leq &C_{\alpha}^{(4)} \kappa^{-2\alpha} e^{-\alpha \kappa R},
  \end{align*}
  where $C_{\alpha}^{{j}}$ $(j=1,2,3,4)$ are constants independent of $R$. These two estimates with Theorems \ref{thm:reconstrucion-d-1},  \ref{thm:reconstrucion-d-2},  \ref{thm:reconstrucion-n-1}, and  \ref{thm:reconstrucion-n-2}, allow us to define indicator functions by
  \begin{align*}
 W_k(\bm{ z })   & = \Big\{ \sum\limits_j \dfrac{|(\phi^{(k)}_{\bm{ z }},\psi_{k,j})_{L^2(S_{R} )} |^2 }{| \lambda_{k,j} | }     \Big\}^{-1} \quad \mathrm{ for } \ k=1,2,
  \end{align*}
where $\phi^{(1)}_{\bm{ z }}(\cdot )=\overline{\Phi_{\kappa}(\cdot ,\bm{ z })}$,  $\phi^{(2)}_{\bm{ z }} (\hat{\bm{ x }})= e^{-\mathrm{ i } \kappa \hat{\bm{ x }} \cdot \bm{ z }} $, and $(\lambda_{1,j},\psi_{1,j})_{j \in \mathbb{N}}$ and  $(\lambda_{2,j},\psi_{2,j})_{j \in \mathbb{N}}$ are the eigensystems of the operators $(\mathcal{T}\mathcal{N})_{\#}$ and  $(\mathcal{Q}\mathcal{N}\mathcal{Q}^{\top}\mathcal{R})_{\#}$ respectively.
\end{remark}

\section{Numerical examples}
We now report several numerical examples that validate the approximate near-field factorization methods. For the inversion, the sampling points are placed on $B_R$. The synthetic data $u^{\mathrm{ sc } }(\bm{ x }_i,\bm{ x }_j)$ and $u^{\mathrm{ sc } }_{\mathrm{ pr } }(\bm{ x }_i,\bm{ x }_j)$ $(i,j=1,2,\cdots,J)$ are obtained by applying the boundary integral equation method to the direct problem with the Dirichlet boundary condition. The points $\bm{ x }_i=R(\cos\theta_i,\sin\theta_i)$ are placed at equally spaced locations on $S_R$ $(i=1,\cdots,J)$ and fix $R=5$ and $J=128$ in all examples. The sensitivity of the inversion algorithm to perturbation is evaluated by adding the noise in the following way.
\begin{align*}
  u^{\mathrm{ sc },\delta }(\bm{ x }_i,\bm{x}_j) &=
  u^{\mathrm{ sc }  }(\bm{ x }_i,\bm{x}_j) + \delta |  u^{\mathrm{ sc }  }(\bm{ x }_i,\bm{x}_j) | \frac{\xi_{i,j}}{\| \xi \|_2},\\
    u^{\mathrm{ sc },\delta }_{\mathrm{ pr } }(\bm{ x }_i,\bm{x}_j) &=
  u^{\mathrm{ sc }  }_{\mathrm{ pr } }(\bm{ x }_i,\bm{x}_j) + \delta |  u^{\mathrm{ sc } }_{\mathrm{ pr } }(\bm{ x }_i,\bm{x}_j) | \frac{\xi_{i,j}}{\| \xi \|_2},
\end{align*}
 for $ \delta>0$, where $\xi=(\xi_{i,j})_{i,j=1}^{J}=\xi^{(1)}+\mathrm{ i } \xi^{(2)}$ are complex-valued matrix and the components of $\xi^{(1)}$ and $\xi^{(2)}$ are drawn independently from the standard normal distribution. 

To approximate the operators $\mathcal{T}$, $\mathcal{Q}$ and $\mathcal{R}$, we introduce the truncated operators
\begin{align*}
  ( \mathcal{T}_{M_{1}}\phi)(\bm{ x }) & =\int\limits_{ S_{R}  } K_{\mathcal{T}_{M_1}}({\bm x},\bm{ y }) \phi(\bm{ y }) {\rm d}s(\bm{y }), 
 K_{\mathcal{T}_{M_1}}(\bm{ x },\bm{ y }) \coloneq -\sum_{n =-M_1}^{M_1}\dfrac{\overline{H^{(1)}_n(\kappa R)} }{H^{(1)}_n(\kappa R)} \frac{e^{\mathrm{ i } n (\theta_{\bm{ x }}-\theta_{\bm{ y }})}}{2\pi R},\\
  (\mathcal{Q}_{M_{2}}h)(\hat{\bm{ x }})  & = \int\limits_{ S_{R}  } K_{\mathcal{Q}_{M_2}}(\hat{\bm x},\bm{ y }) h(\bm{ y }) \,{\rm d}s(\bm{y }),
  K_{\mathcal{Q}_{M_2}}(\hat{\bm x},\bm{ y }) \coloneq  \sum_{n =-M_2}^{M_2}\dfrac{2(-\mathrm{ i } )^{n+1} }{ H^{(1)}_n(\kappa R  )} \frac{e^{\mathrm{ i } n (\theta_{\hat{\bm x}}-\theta_{\bm{ y }})}}{\pi R},\\
  (\mathcal{R}_{M_{3}} g)(\hat{ \bm{x}})& =  \int\limits_{\mathbb{S}  } K_{\mathcal{R}_{M_3}}(\hat{\bm x},\bm{ d }) g(\bm{ d }) \,{\rm d}s(\bm{d }),\,
                                  K_{\mathcal{R}_{M_3}}(\hat{\bm x},\bm{d}) \coloneq  \sum_{n =-M_3}^{M_3} \frac{e^{\mathrm{ i } n (\theta_{\hat{\bm{ x }}}-\theta_{\bm{ d }}+\pi)}}{2\pi} .
\end{align*}
\begin{remark}
  \begin{itemize}
  \item[(1)] It is  straightforward  to see that $\mathcal{T}_{M_1}\colon L^2(S_R)\to L^2(S_R)$ converges pointwise to $\mathcal{T}\colon L^2(S_R)\to L^2(S_R)$ as $M_1\to+\infty$. Moreover, $\mathcal{N}\colon L^2(S_R)\to L^2(S_R)$ is compact. Then $\| \mathcal{T}_{M_{1}} \mathcal{N} - \mathcal{T}\mathcal{N} \|_{ L^2(S_R)\to L^2(S_R)}\to 0$ as $M_1\to+\infty$.

  \item[(2)] We claim $\| \mathcal{Q}_{M_{2}} -\mathcal{Q}\|_{L^2(S_R)\to L^2(\mathbb{S} )} \leq \frac{C}{\sqrt{ R }} \frac{1}{2^{M_2}}$, where $C>0$ is a constant independent of $R$. For $h \in  L^{2}(S_R)$ and $h = \sum_{n \in \mathbb{Z}} h_n \frac{e^{\mathrm{ i }n\theta }}{\sqrt{ 2\pi R }}$, 
    estimating the $L^2$-norm of $(\mathcal{Q}-\mathcal{Q}_{M_2})h $ yields
        \begin{equation*}
          \|(\mathcal{Q}-\mathcal{Q}_{M_2})h\|_{L^2(\mathbb{S} )}^{2}
         = \frac{8}{\pi R} \sum_{| n | \geq M_2+1}\frac{|  h_{n} |^{2} }{| H_n^{(1)}(\kappa R)|^2}.
    \end{equation*}
    Due to the fact that
$n(\frac{e \kappa R}{n})^{2n} \to 0 $ as $n\to\infty$,
we find that $ n(\frac{e \kappa R}{n})^{2n} $ is bounded.
Using the relation $H^{{(1)}}_{-n}(t)=(-1)^nH^{(1)}_n(t)$  for $t>0$ and $n \in \mathbb{Z}$ (see eq. 10.4.2 in \cite{olverNISTHandbookMathematical2010}), and the asymptotic behavior (see eq. 10.19.2 in \cite{olverNISTHandbookMathematical2010})
    \begin{equation*}
-\mathrm{ i } H_{n}^{(1)}(t) \sim \sqrt{ \frac{2}{\pi n} } (\frac{e t}{2n})^{-n} \quad n \to +\infty,
    \end{equation*}
    we obtain
        \begin{align*}
          \|(\mathcal{Q}-\mathcal{Q}_{M_2})\psi\|_{L^2(\mathbb{S} )}^{2}
          \leq & \frac{C}{R} \sum_{| n | \geq M_2+1} n(\frac{e \kappa R}{2n})^{2n} |  \psi_{n} |^{2} \\
              \leq &  \frac{C}{2^{2M_2}  R} \sum_{| n | \geq M_2+1} n(\frac{e \kappa R}{n})^{2n} |  \psi_{n} |^{2}
          \leq   \frac{C}{2^{2M_2}  R} \|\psi\|_{L^2(S_R)}^{2},
    \end{align*}
where $C>0$ is a constant independent of $R$.

\item[(3)] It is easy to verify that both $\mathcal{R}_{M_3}\colon L^2(\mathbb{S} )\to L^2(\mathbb{S} )$ and  $\mathcal{R}_{M_3}^{\top}\colon L^2(\mathbb{S} )\to L^2(\mathbb{S} )$  converge pointwise to $\mathcal{R}\colon L^2(\mathbb{S} )\to L^2(\mathbb{S} )$ and $\mathcal{R}^{\top}\colon L^2(\mathbb{S} )\to L^2(\mathbb{S} )$,  respectively as $M_3\to+\infty$. With  the equality $\|\mathcal{Q}^{\top}\mathcal{R}-\mathcal{Q}^{\top}\mathcal{R}_{M_3}\|_{L^2(\mathbb{S} )\to L^2(S_R)}=\|\mathcal{R}^{\top}\mathcal{Q}-\mathcal{R}^{\top}_{M_3}\mathcal{Q}\|_{L^2(S_R)\to L^2(\mathbb{S} )}$ and the compactness of $\mathcal{Q}$, we decude  that  $ \|\mathcal{Q}^{\top}\mathcal{R}-\mathcal{Q}^{\top}\mathcal{R}_{M_3}\|_{L^2(\mathbb{S} )\to L^2(S_R)}\to 0$ as $M_3\to+\infty$.
  \end{itemize}
\end{remark}
In what follows, the parameters are fixed as $M_1=M_2=M_3=100$ in all numerical examples.

The discrete approximations of $\mathcal{T}$, $\mathcal{N}$ and $\mathcal{N}_{\mathrm{ pr } }$ are given by the matrices $\textbf{T}=(K_{\mathcal{T}_{M_1}}(\bm{ x}_{i} ,\bm{ x }_j))_{i,j=1}^J$, $\textbf{N}=(u^{\mathrm{ sc } }(\bm{ x }_i,\bm{ x }_j))_{i,j=1}^J$ and $\textbf{N}_{\mathrm{ pr } }=(u^{\mathrm{ sc } }_{\mathrm{ pr } }(\bm{ x }_i,\bm{ x }_j))_{i,j=1}^J$ respectively. Then the operators $\mathcal{T}\mathcal{N}$ and $\mathcal{T}\mathcal{N}_{\mathrm{ pr } }$ can be approximated by $\textbf{TN}$ and  $\textbf{TN}_{\mathrm{ pr } }$. Define the perturbation measurements $\textbf{N}_{\delta}=(u^{\mathrm{ sc },\delta }(\bm{ x }_i,\bm{ x }_j))_{i,j=1}^J$ and  $\textbf{N}_{\mathrm{ pr }, \delta}=(u^{\mathrm{ sc },\delta }_{\mathrm{ pr } }(\bm{ x }_i,\bm{ x }_j))_{i,j=1}^J$. Let $\bm{ d }_i=(\cos\theta_i,\sin\theta_i)$ $i=1,2\cdots,J$. The discrete counterparts of $\mathcal{Q}$ and $\mathcal{R}$ are defined as $\textbf{Q}=(K_{\mathcal{Q}_{M_2}}(\bm{ d}_{i} ,\bm{ x }_j))_{i,j=1}^J$  and $\textbf{R}=(K_{\mathcal{R}_{M_3}}(\bm{ d}_{i} ,\bm{ d }_j))_{i,j=1}^J$ respectively.  Then $\mathcal{Q}\mathcal{N}\mathcal{Q}^{\top}R$ is approximated by $\textbf{QNQ}^{\top}\textbf{R}$. Employing these matrices, we can compute the indicator functions $W_1$ and $W_2$.

\begin{example}\label{exam:roundedsquare}
  We present numerical tests for a rounded-square obstacles, which is parameterized by
\begin{equation*}
\bm{ x }(t)=(\cos^3 t + \cos t, \sin^3t + \sin t)^{\top}\quad 0\leq t\leq 2\pi,
\end{equation*}
 with noisefree data. The reconstruction results with $\textbf{N}$ and $\textbf{N}_{\mathrm{ pr } }$ are shown in Figure \ref{fig:roundedsquare}, where the exact shape is drawn with a black line.
Reconstructions obtained with the approximate factorization methods are comparable to those produced by the corresponding factorization methods.
  \begin{figure}[htbp!]
    \centering
    \begin{subfigure}[b]{0.24\textwidth}
      \centering
      \includegraphics[width=\textwidth]{ 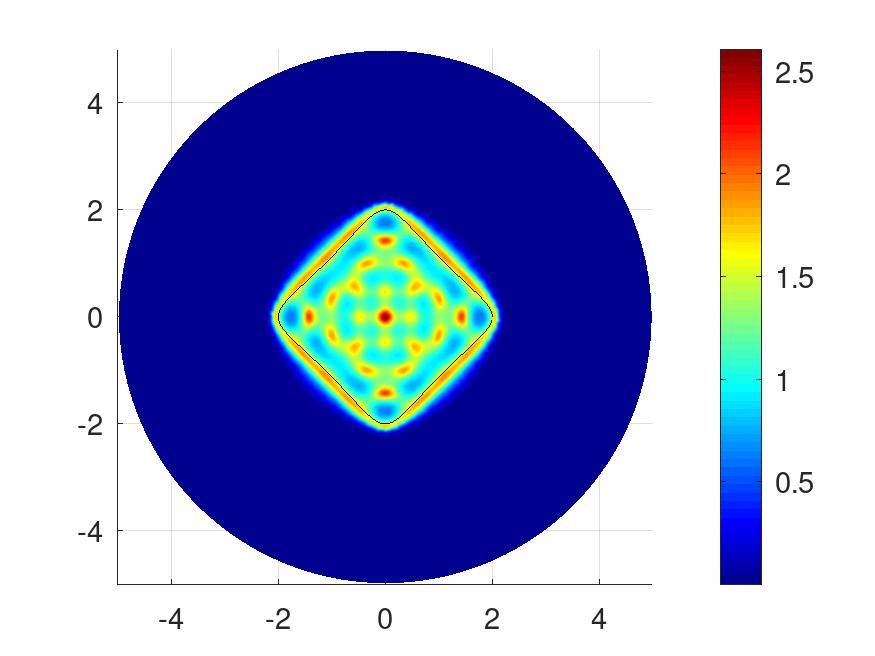}
      \caption{$W_1$ with $\textbf{N}$}
      \label{fig:roundedsquare-1}
    \end{subfigure}
    \hfill
    \begin{subfigure}[b]{0.24\textwidth}
      \centering
      \includegraphics[width=\textwidth]{ 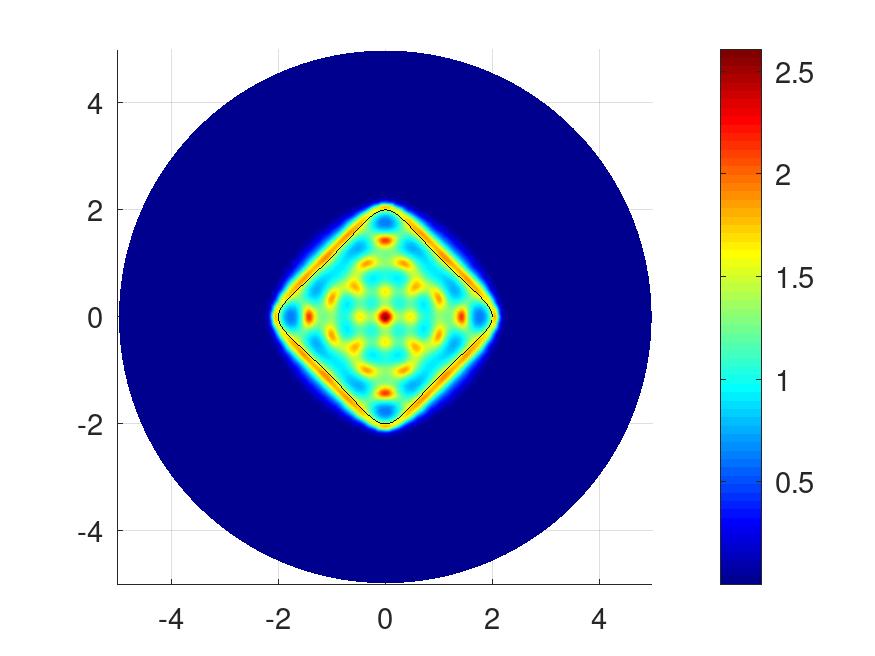}
      \caption{$W_1$  with $\textbf{N}_{\mathrm{ pr } }$}
      \label{fig:roundedsquare-2}
    \end{subfigure}
    \hfill
    \begin{subfigure}[b]{0.24\textwidth}
      \centering
      \includegraphics[width=\textwidth]{ 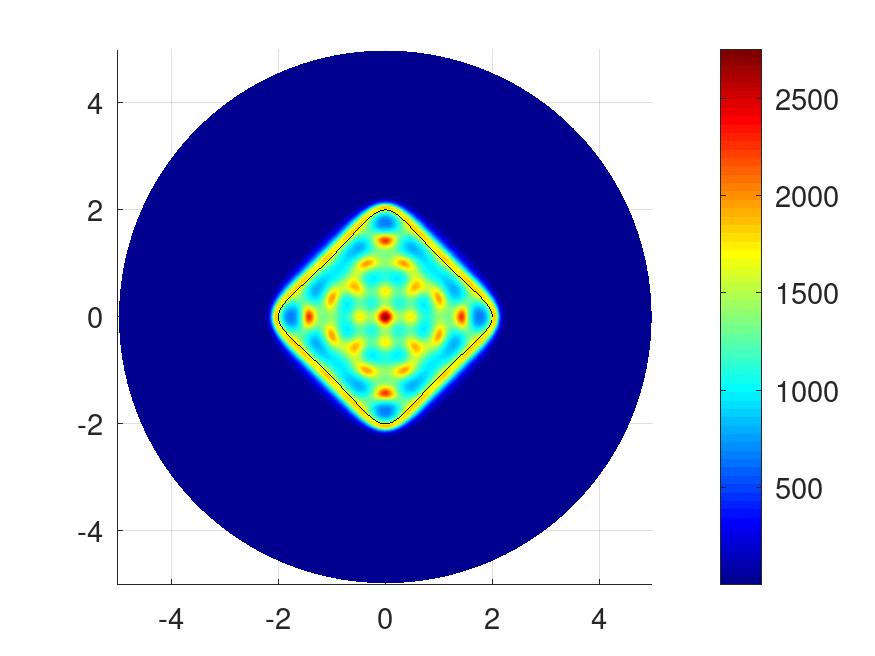}
      \caption{$W_2$  with $\textbf{N}$}
      \label{fig:roundsquare-3}
    \end{subfigure}
        \hfill
    \begin{subfigure}[b]{0.24\textwidth}
      \centering
      \includegraphics[width=\textwidth]{ 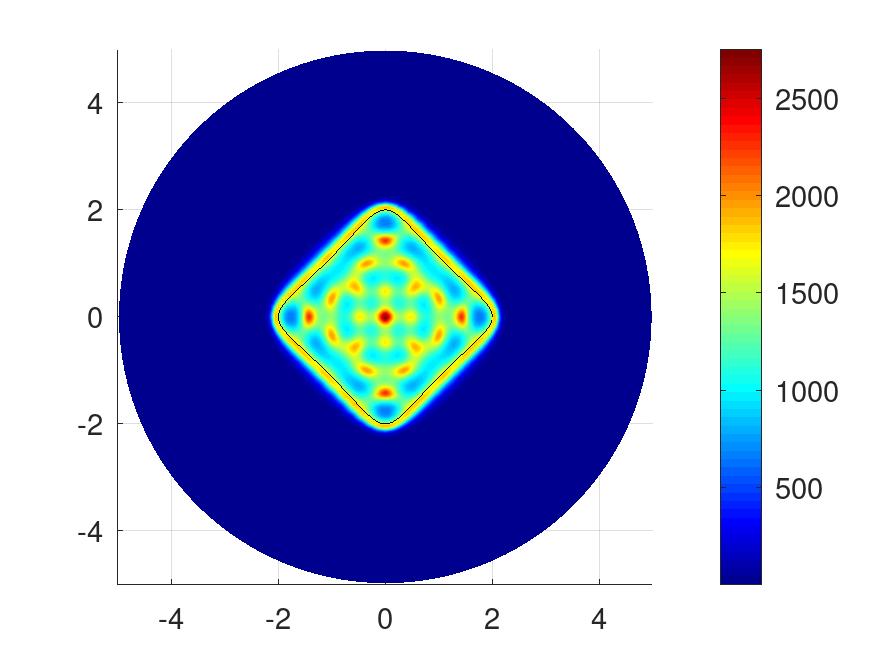}
      \caption{$W_2$  with $\textbf{N}_{\mathrm{ pr } }$}
      \label{fig:roundsquare-4}
    \end{subfigure}
    \caption{Example \ref{exam:roundedsquare}: the reconstruction of a rounded-square obstacle.}
    \label{fig:roundedsquare}
  \end{figure}
\end{example}

\begin{example}\label{exam:kite}
  We perform a numerical test for a kite-shape obstacle. The kite-shaped scatter is parameterized by
  \begin{equation*}
\bm{ x }(t)= (\cos t + 0.65\cos 2t-0.65, 1.5\sin t)^{\top}  \quad 0\leq t\leq 2\pi.
  \end{equation*}
Figure \ref{fig:kite} displays the reconstructions obtained from noise-free data, $2\%$ noise and  $5\%$ noise, respectively, with exact boundaries marked by solid black lines.  The proposed approach yields satisfactory reconstructions despite the nonconvexity of the scatter.
 \begin{figure}[htbp!]
    \centering
    \begin{subfigure}[b]{0.31\textwidth}
      \centering
      \includegraphics[width=\textwidth]{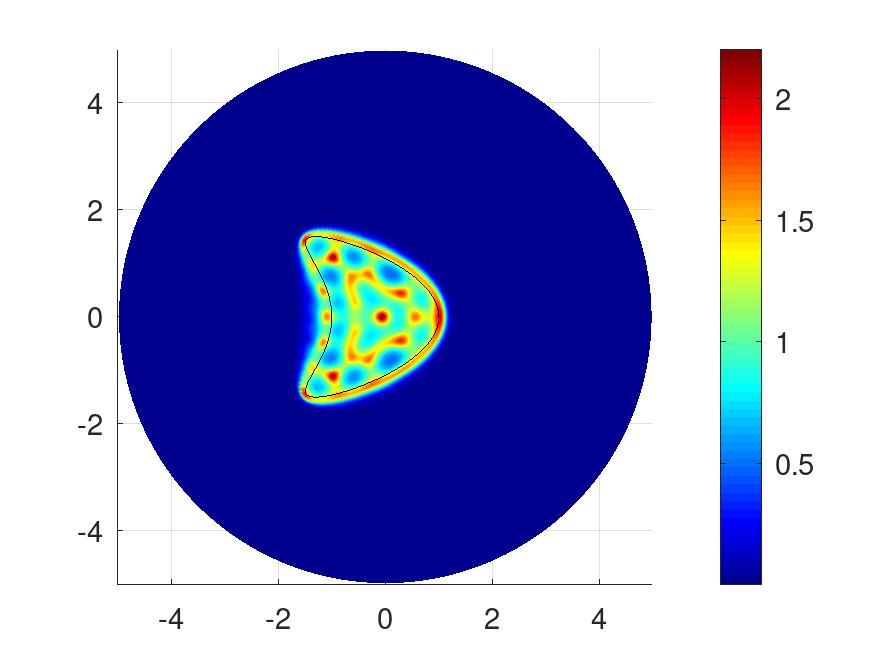}
      \caption{No noise}
      \label{fig:kite-w1-1}
    \end{subfigure}
  \hfill
    \begin{subfigure}[b]{0.31\textwidth}
      \centering
      \includegraphics[width=\textwidth]{ 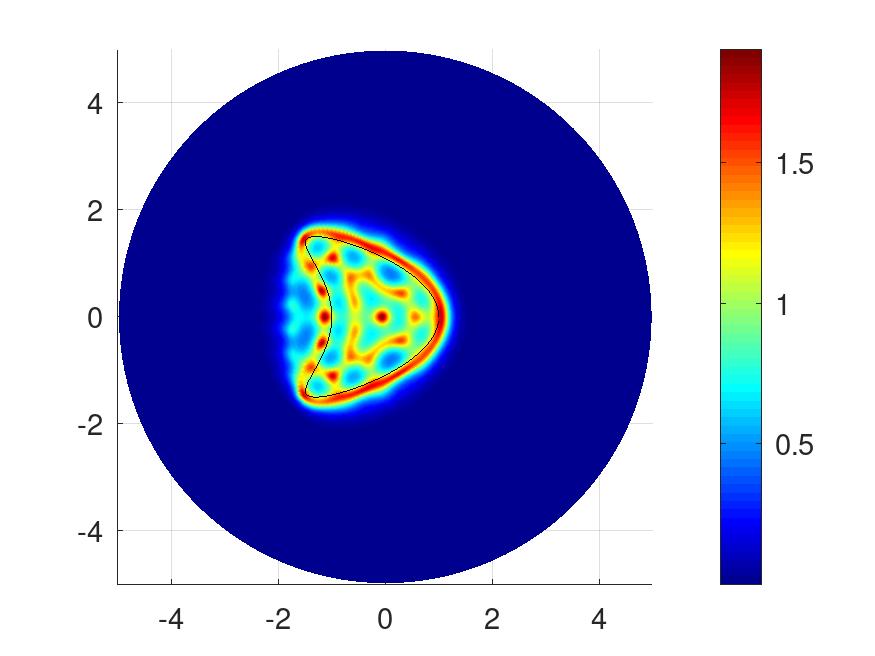}
      \caption{$2 \%$ noise}
      \label{fig:kite-w1-2}
    \end{subfigure}
    \hfill
    \begin{subfigure}[b]{0.31\textwidth}
      \centering
      \includegraphics[width=\textwidth]{ 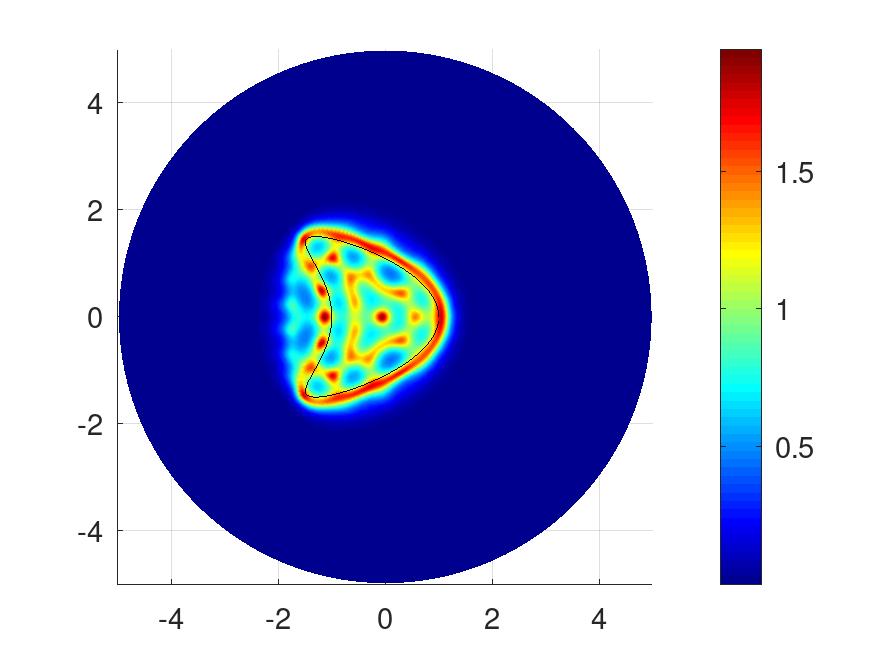}
      \caption{$5\%$ noise}
      \label{fig:kite-w1-3}
    \end{subfigure}
    
    \begin{subfigure}[b]{0.31\textwidth}
      \centering
      \includegraphics[width=\textwidth]{ 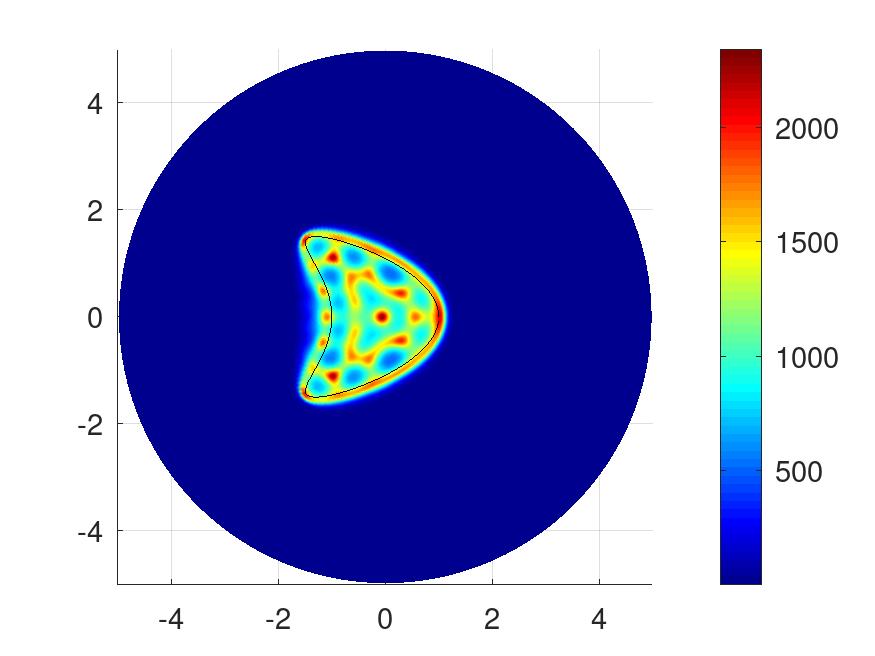}
      \caption{No noise}
      \label{fig:kite-w2-1}
    \end{subfigure}
    \hfill
    \begin{subfigure}[b]{0.31\textwidth}
      \centering
      \includegraphics[width=\textwidth]{ 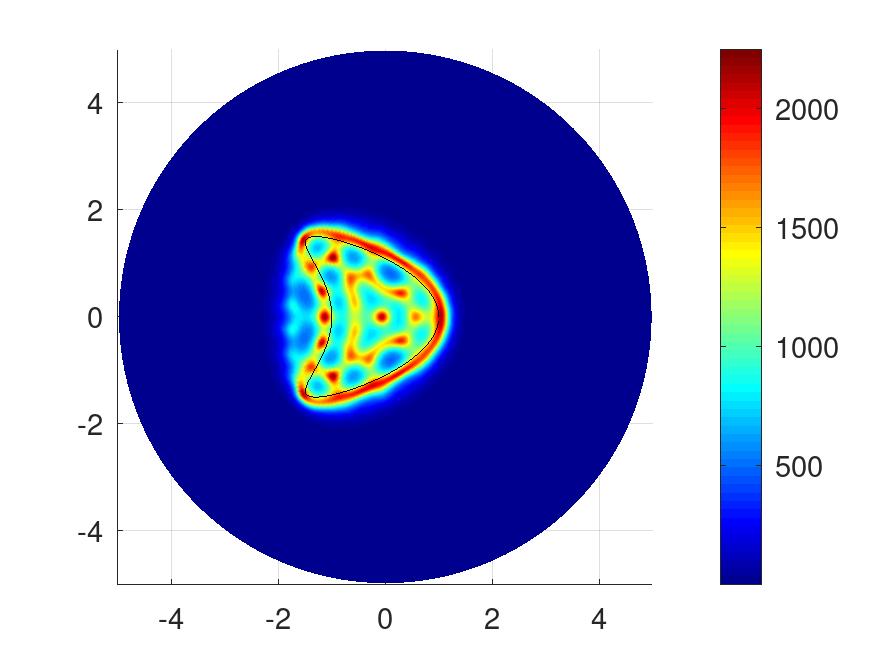}
      \caption{$2 \%$ noise}
      \label{fig:kite-w2-2}
    \end{subfigure}
    \hfill
    \begin{subfigure}[b]{0.31\textwidth}
      \centering
      \includegraphics[width=\textwidth]{ 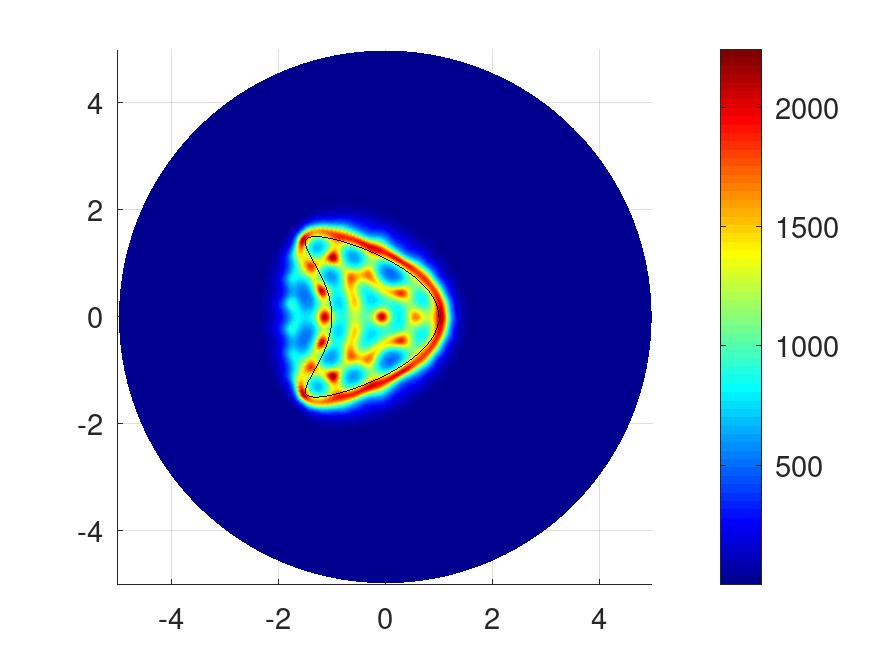}
      \caption{$5\%$ noise}
      \label{fig:kite-w2-3}
    \end{subfigure}
    \caption{Example \ref{exam:kite}: the $j$-th row corresponds to the reconstruction results of the indicator function $W_j$ ($j=1,2$).}
    \label{fig:kite}
  \end{figure}
\end{example}

\begin{example}\label{exam:two}
  We consider a numerical example involving two disjoint obstacles, which are described as follows.
 \begin{align*}
  \bm{ x }_1(t) & = (-1,5+  \cos t, -1.5 + 0.5 \sin t)^{\top} \quad 0\leq t\leq 2\pi, \\
 \bm{ x }_2 (t) & =(2 + \cos t + 0.2\cos 3t, 2+ \sin t + 0.2\sin 3t)^{\top}  \quad 0\leq t\leq 2\pi,
 \end{align*}
 The reconstruction obtained by the indicator functions are displayed in Figure \ref{fig:two}, where their exact shape is drawn with a black line.  The proposed method provides accurate and stable reconstruction.
  \begin{figure}[htbp!]
    \centering
    \begin{subfigure}[b]{0.31\textwidth}
      \centering
      \includegraphics[width=\textwidth]{ 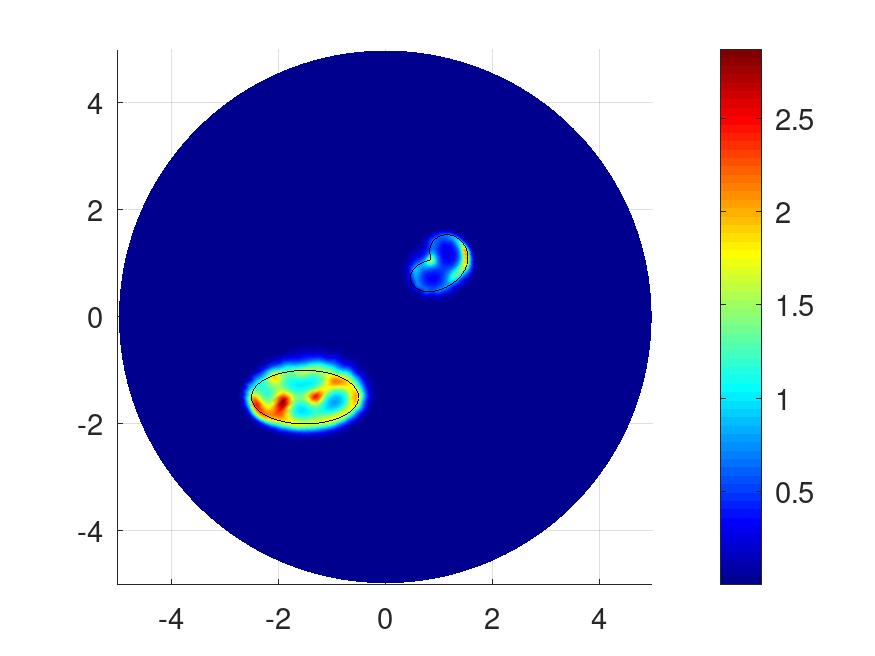}
      \caption{No noise}
      \label{fig:two-w1-1}
    \end{subfigure}
    \hfill
    \begin{subfigure}[b]{0.31\textwidth}
      \centering
      \includegraphics[width=\textwidth]{ 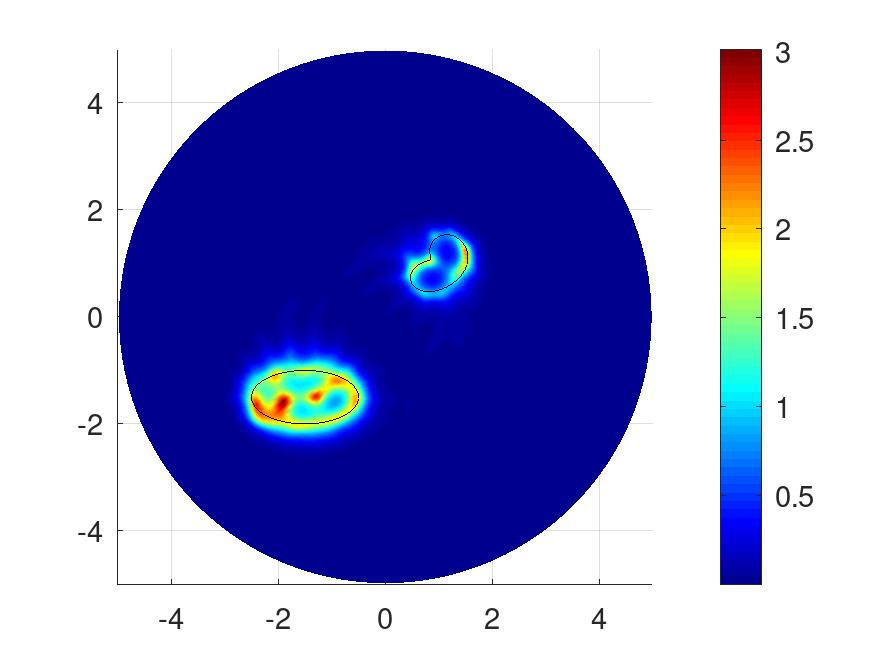}
      \caption{$2 \%$ noise}
      \label{fig:two-w1-2}
    \end{subfigure}
    \hfill
    \begin{subfigure}[b]{0.31\textwidth}
      \centering
      \includegraphics[width=\textwidth]{ 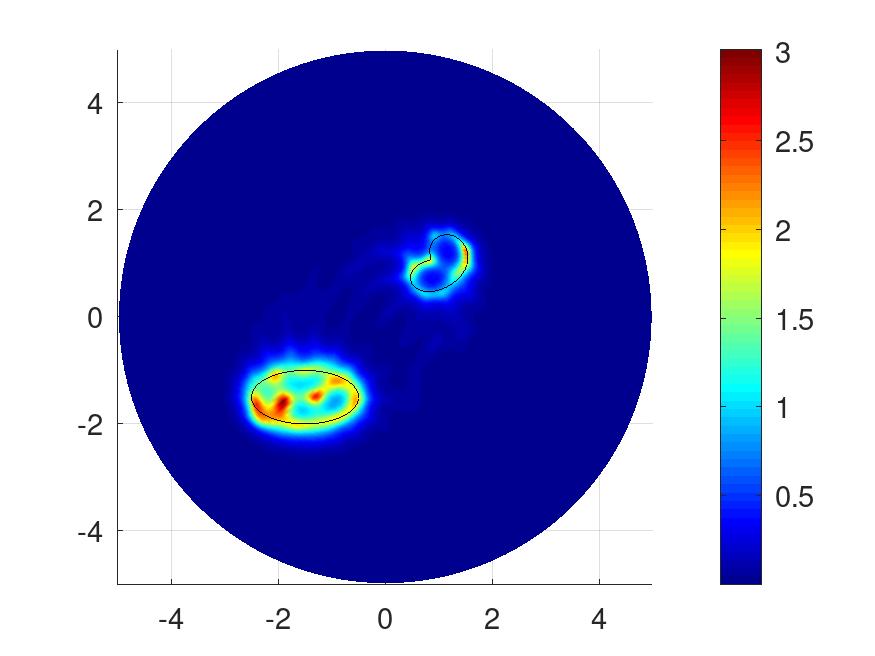}
      \caption{$5\%$ noise}
      \label{fig:two-w1-3}
    \end{subfigure}
    
    \begin{subfigure}[b]{0.31\textwidth}
      \centering
      \includegraphics[width=\textwidth]{ 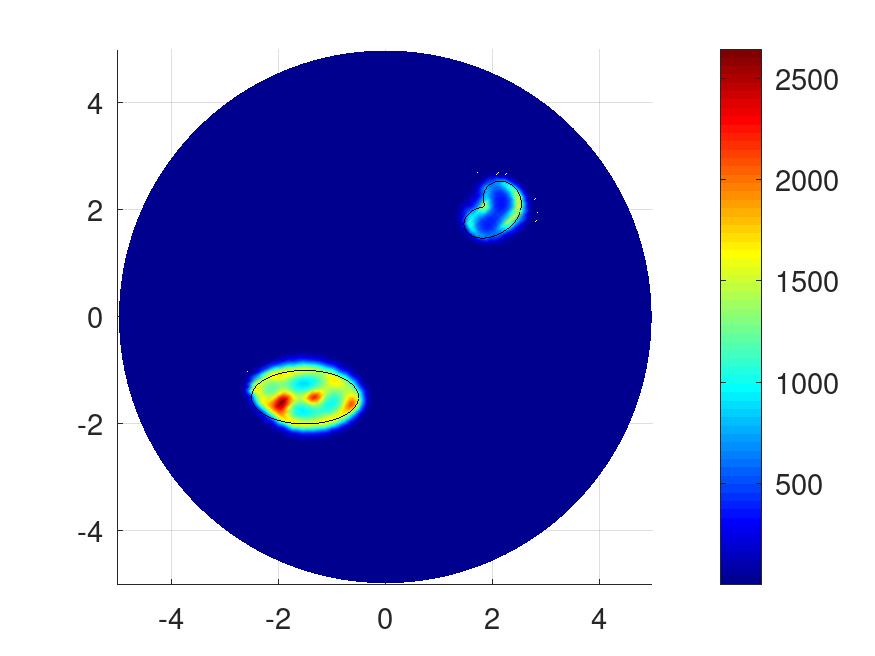}
      \caption{No noise}
      \label{fig:two-w2-1}
    \end{subfigure}
    \hfill
    \begin{subfigure}[b]{0.31\textwidth}
      \centering
      \includegraphics[width=\textwidth]{ 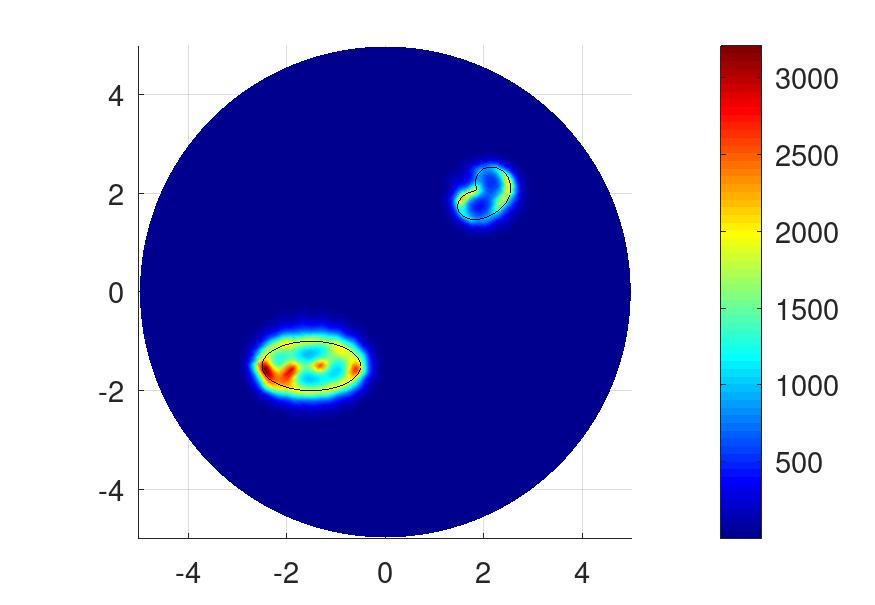}
      \caption{$2 \%$ noise}
      \label{fig:two-w2-2}
    \end{subfigure}
    \hfill
    \begin{subfigure}[b]{0.31\textwidth}
      \centering
      \includegraphics[width=\textwidth]{ 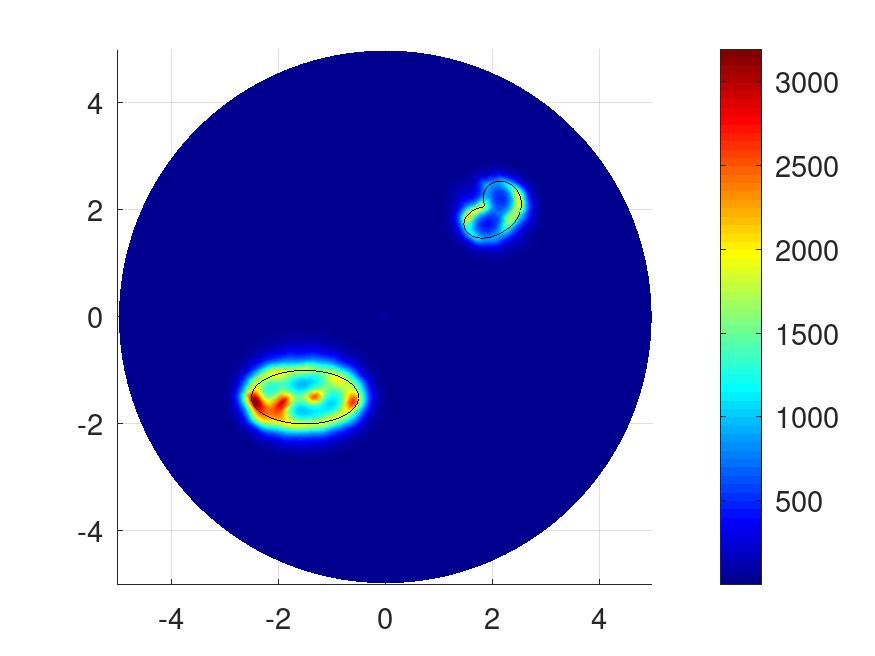}
      \caption{$5\%$ noise}
      \label{fig:two-w2-3}
    \end{subfigure}
    \caption{Example \ref{exam:two}:the $j$-th row corresponds to the reconstruction results of the indicator function $W_j$ ($j=1,2$).}
    \label{fig:two}
  \end{figure}
\end{example}

\bibliographystyle{siamplain}
\bibliography{references}

\end{document}

%% file: ex_shared.tex
\usepackage{lipsum}
\usepackage{amsfonts}
\usepackage{graphicx}
\usepackage{epstopdf}
\usepackage{algorithmic}
\usepackage{algorithm}
\usepackage{latexsym,amsmath,amssymb,mathrsfs,bm,mathtools}
\usepackage{epsf,epsfig,color,cases}
\usepackage{graphics,multirow,marginnote,enumerate}
\usepackage{latexsym}
\usepackage{caption}
\usepackage{float}
\usepackage{subcaption}

\usepackage{enumitem}
\usepackage{showkeys}

\ifpdf
  \DeclareGraphicsExtensions{.eps,.pdf,.png,.jpg}
\else
  \DeclareGraphicsExtensions{.eps}
\fi

\newsiamremark{remark}{Remark}
\newsiamremark{hypothesis}{Hypothesis}
\crefname{hypothesis}{Hypothesis}{Hypotheses}
\newsiamthm{claim}{Claim}
\newsiamremark{fact}{Fact}
\crefname{fact}{Fact}{Facts}

\newsiamremark{example}{Example}

\headers{Factorization methods for inverse biharmonic scattering}{T. Zhu}

\title{Approximate near-field factorization methods for inverse biharmonic scattering\thanks{This work is supported by the National Natural Science Foundation of China (No. 12601807).}
}

\author{Tielei Zhu\thanks{College of Mathematics and Information Science, Henan University of Economics and Law, Zhengzhou, Henan, 450046, China (\email{zhutielei@126.com}).}
}

\usepackage{amsopn}
